\documentclass[11pt]{amsart}
\usepackage{amsmath,amssymb,amsthm,mathtools}
\usepackage[margin=1.05in]{geometry}
\usepackage{booktabs}
\usepackage{xcolor}
\usepackage[pdftitle={Characters of the complex exceptional groups at elements of order 3},pdfauthor={Chayan Karmakar},colorlinks=true,linkcolor=blue!50!black,citecolor=blue!50!black]{hyperref}

\newcommand{\C}{\mathbb{C}}
\newcommand{\Z}{\mathbb{Z}}
\newcommand{\Q}{\mathbb{Q}}
\newcommand{\Zp}{\Z_{(\pi)}}
\newcommand{\Spin}{\mathrm{Spin}}

\newcommand{\SL}{\mathrm{SL}}
\newcommand{\GL}{\mathrm{GL}}
\newcommand{\Ga}{\widehat{G}}
\newcommand{\vp}{\varpi}
\newcommand{\cO}{\mathcal{O}}
\newcommand{\ord}{\operatorname{ord}}

\theoremstyle{plain}
\newtheorem{theorem}{Theorem}[section]
\newtheorem{proposition}[theorem]{Proposition}
\newtheorem{lemma}[theorem]{Lemma}
\newtheorem{corollary}[theorem]{Corollary}
\newtheorem*{theoremA}{Theorem A}
\newtheorem*{theoremB}{Theorem B}
\newtheorem*{theoremC}{Theorem C}
\newtheorem*{theoremD}{Theorem D}
\theoremstyle{definition}
\newtheorem{definition}[theorem]{Definition}

\newtheorem{observation}[theorem]{Observation}
\theoremstyle{remark}
\newtheorem{remark}[theorem]{Remark}

\title[Exceptional characters at elements of order $3$]{Characters of the complex
	exceptional groups at elements of order $3$}

\begin{document}
	
	\begin{abstract}
Let $G$ be a simply connected complex group of type $G_2$, $F_4$,
$E_6$, $E_7$ or $E_8$. We compute its irreducible characters at elements
of adjoint order three. For a fixed element, we compare its centralizer
in $G$ with the centralizer in the dual group determined by the shifted
highest weight. On each residue class of the shifted weight modulo
three times the weight lattice, the character value is, up to a root
of unity, the product of a Weyl dimension polynomial and an invariant
polynomial.

The invariant polynomial is nonconstant in 28 cases and splits into
linear factors over the complex numbers in exactly three of them.
In 24 of the 28 cases we prove by $3$-adic arguments that the character
never vanishes. In three others it vanishes at infinitely many dominant
weights. The one case left open occurs in type $E_6$. We derive necessary
congruences for a zero and rule out zeros when each of the six scaled
labels lies between 1 and 600.

We also determine the sign of the character at the principal element of
adjoint order three. In type $G_2$ we obtain a three-factor
character formula along a one-parameter family in the subgroup of
type $A_2$ generated by the long root subgroups.
\end{abstract}
	
    \author[Chayan Karmakar]{Chayan Karmakar$^{\mathrm a}$}
    \dedicatory{\normalfont $^{\mathrm a}$Independent Researcher, Howrah, West Bengal 711104, India\\
    Corresponding author: \href{mailto:karmakar.baban28@gmail.com}{\texttt{karmakar.baban28@gmail.com}}}
    \maketitle
	
	\section{Introduction}
	
Let $t$ be an element of finite order in a connected complex reductive
group $G$. Write $\chi_\lambda$ for the irreducible character of highest
weight $\lambda$. For which $\lambda$ does $\chi_\lambda(t)$ vanish?
When it does not vanish, can we express its value as a fixed multiple
of the dimension of an irreducible representation of another group?
We consider these questions for the five exceptional groups and elements
$t$ whose image in the adjoint group has order three.

    Kostant~\cite{Kos} showed that every irreducible character takes one of
	the values $0,\pm1$ at the principal element, whose image in the adjoint
	group has order equal to the Coxeter number. For $\GL_n(\C)$,
	Littlewood and Richardson~\cite{LR} and Prasad~\cite{Pr} considered
	elements obtained by twisting torus coordinates by roots of unity.
	At these elements every nonzero character value factors, up to sign,
	as a product of characters of smaller general linear groups.
	Ayyer and Kumari~\cite{AK} obtained analogous formulas for the other
	classical groups. For a general connected reductive group, Nadimpalli,
	Pattanayak and Prasad~\cite{NPP} studied the principal torsion elements
	$\rho^\vee(e^{2\pi i/m})$. See also Polo~\cite{Polo} and Reeder~\cite{Re2}.

We studied the corresponding questions for involutions in~\cite{Kar,KarF4,KarE}.
In types $E_6$, $E_7$ and $E_8$, a character which is nonzero at the
principal involution is nonzero at every inner involution. At adjoint
order three, two shifted highest weights in the same residue class can
give different answers to the vanishing question. Consider, for instance,
the class $A_4A_1T_1$ in $E_6$. On the residue orbit of $\rho$, the
character vanishes precisely when the three $A_2$ components of a suitable
Weyl translate of the shifted weight have equal norm (Theorem~C).

To explain where these three components come from, we compare the
centralizer of $t$ with a centralizer in the dual group, following
Reeder~\cite[Proposition~2.1]{Re2}. The roots of the latter give a
Weyl dimension factor in the character formula. If the centralizer of
$t$ has more roots, the quotient, when nonzero, is an invariant
polynomial of positive degree. We ask when it splits into linear factors
and when it vanishes at a dominant integral weight.

    \subsection{Notation and main results}
	From now on $G$ is simply connected of type $G_2$, $F_4$, $E_6$, $E_7$
	or $E_8$. We number the simple roots as in Bourbaki~\cite{Bou}.
	Since $\chi_\lambda(ct)=\lambda(c)\chi_\lambda(t)$ for $c\in Z(G)$
	and $\chi_\lambda(t^{-1})=\overline{\chi_\lambda(t)}$ for torsion $t$,
	it suffices to consider one representative up to conjugacy, multiplication
	by the centre and inversion. We choose representatives of order three
	except in the two classes of type $A_4A_1T_1$ and $D_5T_1$ in $E_6$,
	where every lift has order nine.
	For a fixed torus representative define
	\[
	 h_\lambda(t)=
	 \begin{cases}
	 \chi^\circ_\lambda(t)=\lambda(t)^{-1}\chi_\lambda(t),&\ord(t)=9,\\
	 \chi_\lambda(t),&\ord(t)=3.
	 \end{cases}
	\]
	Thus $h_\lambda(t)\in\Z[\omega]$, with $\omega=e^{2\pi i/3}$.
	For order nine the normalization depends on the chosen torus representative.
	The label $C_3$ in Table~\ref{tab:classes} denotes the class of the principal
	element $\exp(2\pi i\rho^\vee/3)$ up to the centre.
	
	Write $\lambda=\sum a_i\vp_i$, $\nu=\lambda+\rho=\sum n_i\vp_i$ with $n_i=a_i+1$, and
	$n_\alpha=\langle\nu,\alpha^\vee\rangle$ for a root $\alpha$. The class of $\nu$ modulo
	$3P$ determines the element $\hat s_\nu=\nu(\omega)$ of the dual torus, whose centralizer
	in the dual group has root system $\{\beta^\vee:\beta\in B_\nu\}$, where
	\[
	B_\nu=\{\beta\in\Phi:\ n_\beta\equiv0\pmod 3\}.
	\]
	
	\begin{theoremA}[Theorems~\ref{thm:reduction}, \ref{thm:single} and~\ref{thm:regimes}]
		Let $t$ be a representative in Table~\ref{tab:classes}, with centralizer root system
		$\Phi_t$, and let $\lambda$ be dominant.
		\begin{enumerate}
			\item If $|B_\nu|>|\Phi_t|$, then $\chi_\lambda(t)=0$.
			\item If $|B_\nu|=|\Phi_t|$, then either $\chi_\lambda(t)=0$ for all $\lambda$ in the
			residue orbit of $\nu$, or $B_\nu\cong\Phi_t$ as abstract root systems and
			$h_\lambda(t)=\pm\kappa\,d_\lambda$ up to a cube root of unity, where
			$d_\lambda$ is the dimension of an explicit irreducible representation of the simply
			connected group with root system $B_\nu$ and $\kappa$ is a power of $3$ depending only
			on $t$ and the orbit (Table~\ref{tab:kappa}).
			\item If $|B_\nu|<|\Phi_t|$, then on each residue class modulo $3P$,
			$h_\lambda(t)$ equals $\prod_{\beta\in B_\nu^+}n_\beta$ times a
			$W(B_\nu)$-invariant polynomial of degree at most $|\Phi_t^+|-|B_\nu^+|$.
			This polynomial may vanish identically.
		\end{enumerate}
		The cases occurring for each group are listed in Table~\ref{tab:regimes}.
	\end{theoremA}
	
	\begin{theoremB}[Theorem~\ref{thm:principal}]
		Let $C=\exp(2\pi i\rho^\vee/3)$, which is the class $C_3$ (for $E_7$, up to the centre),
		and $h_\alpha=\langle\rho,\alpha^\vee\rangle$. Then
		\[
		\chi_\lambda(C)=(-1)^{\sum_{\alpha>0}(\lfloor n_\alpha/3\rfloor-\lfloor h_\alpha/3\rfloor)}
		\;\frac{\prod_{\alpha>0,\ 3\mid n_\alpha}n_\alpha}{\prod_{\alpha>0,\ 3\mid h_\alpha}h_\alpha}
		\]
		if the two products have the same number of factors, and $\chi_\lambda(C)=0$
		otherwise.
	\end{theoremB}
	
	We call a pair consisting of a class and a residue orbit an
	\emph{alternating regime} if the invariant polynomial in Theorem~A
	is nonzero and has positive degree. For non-principal involutions in
	the simply laced exceptional groups, only the principal residue orbit
	gives such a case, and the character never vanishes there~\cite{KarE}.
	At adjoint order three the polynomial can vanish even at a regular
	dominant shifted weight.
	
	\begin{theoremC}[Section~\ref{sec:alternating}]
		\leavevmode
		\begin{enumerate}
			\item Each alternating regime has a matched class $t_\cO$ with a nonzero
			single-term formula. On the base coset the ratio $h_\lambda(t)/h_\lambda(t_\cO)$
			is a homogeneous invariant polynomial $g_{t,\cO}(\nu)$. Equation~\eqref{eq:reduced}
			gives the phase on the other cosets. The degree of $g_{t,\cO}$ ranges from $2$ to $27$.
			\item In $E_6$, at $A_4A_1T_1$ on $3A_2$, the character vanishes precisely
			when the three $A_2$ components of $w\nu$ have equal norm. This occurs for
			$\lambda=\vp_4$. In $E_8$, at $D_7T_1$ on $E_6A_2$, vanishing is equivalent
			to self-duality of the $A_2$ component of $w\nu$. An example is
			$\lambda=\vp_7+2\vp_8$.
			\item There are $28$ alternating regimes (counting the two orbits of type $A_4A_1T_1$ of
			$E_6$ separately). In $23$ of them (Table~\ref{tab:units}),
			$g_{t,\cO}(w\nu)$ is a fixed power of $\pi=1-\omega$ times a $\pi$-adic unit.
			For $E_8$, $E_7T_1$ on $E_6A_2$, its valuation depends only on the two
			$A_2$ labels modulo $9$. Thus $\chi_\lambda(t)\ne0$ in these $24$ regimes.
			\item The polynomial $g_{t,\cO}$ splits completely into linear factors over
			$\C$ in exactly three regimes. The table gives the group whose
			irreducible representation supplies the dimension and the factor
			by which to multiply that dimension, up to sign.
			\[
			\begin{array}{cccc}
			G&t&\cO&\text{dimension group and multiplier}\\ \hline
			G_2&A_2&A_1T_1&\SL_3,\quad 1/3\\
			E_6&A_5T_1&D_4T_2&\Spin_8\times\SL_3,\quad 27/4\\
			E_8&D_7T_1&E_6A_2&E_6\times G_2,\quad 54
			\end{array}
			\]
			In the other $25$ cases the normalized character polynomial is never a
			constant multiple of a Weyl dimension polynomial
			(Proposition~\ref{prop:dimform} and Theorem~\ref{thm:nonfactor}).
			\item For $E_7$ at the class $D_6T_1$ on the orbit $D_5A_1T_1$, the character has infinitely
			many zeros, for example at $\lambda=2\vp_1+\vp_2+\vp_4+3\vp_7$. For $E_6$ at the class $D_5T_1$ on
			the orbit $3A_2$ the vanishing question remains open. The residual polynomial
	has a $3$-adic zero in the closure of the base coset. At any integral
			zero there, two of the three $A_2$ norms must agree modulo $3^7$
			(Proposition~\ref{prop:E6necessary}). There is no zero when all six
			scaled labels lie between $1$ and $600$ (Corollary~\ref{cor:E6box}).
			\item In two cases the residual polynomial is a product of root forms and
			an irreducible nonlinear factor. Adjoining the corresponding roots to
			$B_\cO$ gives $A_5+A_1$ in $E_6$ and $A_7$ in $E_7$.
		\end{enumerate}
	\end{theoremC}
	
	\begin{theoremD}[Theorem~\ref{thm:G2product}]
		Let $g=\omega\,\mathrm{diag}(y^2,1,y^{-2})$ with $y\in\C^\times$ in the long-root
		subgroup $\SL_3(\C)\subset G_2(\C)$. For $j\in\Z_{>0}$ and $jm\in\Z$ write
		$\Theta_m(y^j)=(y^{j(m+1)}-y^{-j(m+1)})/(y^j-y^{-j})$.
		For $k,l\ge0$, interpreting the product by continuity,
		\[
		\chi_{k\vp_1+l\vp_2}(g)=\varepsilon_k\;\Theta_l(y)\;\Theta_{\frac{k+l}2}(y^2)\;
		\Theta_{\frac{k+2l}3}(y^3),\qquad \varepsilon_k=1,-1,0\ \text{ for }k\equiv0,1,2\pmod3.
		\]
		In particular $\chi_{k\vp_1+l\vp_2}(\omega I)=\varepsilon_k(l+1)(k+l+2)(k+2l+3)/6$, which, when nonzero, is
		$\pm\frac13$ times the dimension of an irreducible representation of $\SL_3(\C)$.
	\end{theoremD}
	
\subsection{Outline of the proofs}
At a singular element $t$ both the numerator and the denominator of
the Weyl character formula vanish. As in~\cite{KarE}, we approach $t$
along a curve of regular elements of the torus. If the denominator
vanishes to order $m$, only the coefficient of order $m$ in the numerator
enters the character value (Section~\ref{sec:singular}). On the coset
$\nu_0+3P$ this coefficient, apart from a phase, is an alternating
polynomial for $W(B_{\nu_0})$. Hence it is divisible by the product of
the positive coroot forms of $B_{\nu_0}$. If the degrees agree, a single
evaluation determines the quotient (Theorem~A). Specializing along
$\rho^\vee$ gives the sign in Theorem~B.

When the quotient has positive degree, we compute it by comparing
two character values. For each alternating regime we choose a second
class on which the character is a nonzero multiple of the same dimension
polynomial. This common factor cancels in the ratio. We express the
ratio in basic invariants and use interpolation to prove the congruences
of Theorem~C (Section~\ref{sec:alternating}). We give the details of the
coefficient calculations in Section~\ref{sec:computations}.
	
	\section{Preliminaries}\label{sec:prelim}

	\subsection{Root systems and the Weyl character formula}
	Let $G$ be a simply connected simple complex group with maximal torus $T$, root system
	$\Phi\subset X^*(T)\otimes\mathbb R$, positive roots $\Phi^+$ and Weyl group $W$. For
	$\nu\in P=X^*(T)$ put $A_\nu=\sum_{w\in W}\varepsilon(w)e^{w\nu}$, a function on $T$. For a
	dominant weight $\lambda$ the Weyl character formula and the Weyl denominator formula read
	\[
	\chi_\lambda=\frac{A_{\lambda+\rho}}{A_\rho},\qquad
	A_\rho=e^{\rho}\prod_{\alpha\in\Phi^+}\bigl(1-e^{-\alpha}\bigr)
	=\prod_{\alpha\in\Phi^+}\bigl(e^{\alpha/2}-e^{-\alpha/2}\bigr),
	\]
	on the regular set, and $\chi_\lambda$ extends continuously as a Laurent polynomial to all
	of $T$. If $\Psi$ is a reduced root system with positive system $\Psi^+$ and Weyl vector
	$\rho_\Psi$, we write
	\[
	D_\Psi(\eta)=\prod_{\beta\in\Psi^+}\frac{\langle\eta,\beta^\vee\rangle}
	{\langle\rho_\Psi,\beta^\vee\rangle}.
	\]
	By Weyl's dimension formula, if $\eta$ is integral, regular and dominant for $\Psi^+$ then
	$D_\Psi(\eta)$ is the dimension of the irreducible representation with highest weight
	$\eta-\rho_\Psi$ of the simply connected group with root system $\Psi$; and
	$D_\Psi(u\eta)=\varepsilon(u)D_\Psi(\eta)$ for $u\in W(\Psi)$.
	
	\begin{lemma}[Principal specialization]\label{lem:principalspec}
		For $\nu\in P$ and $z\in\C$,
		\[
		A_\nu\bigl(\exp(z\rho^\vee)\bigr)=\prod_{\alpha\in\Phi^+}2\sinh\bigl(\tfrac z2\langle\nu,\alpha^\vee\rangle\bigr).
		\]
		Consequently, whenever $\exp(z\rho^\vee)$ is regular,
		$\chi_\lambda(\exp(z\rho^\vee))=\prod_{\alpha>0}\sinh(zn_\alpha/2)/\sinh(zh_\alpha/2)$
		with $n_\alpha=\langle\lambda+\rho,\alpha^\vee\rangle$ and $h_\alpha=\langle\rho,\alpha^\vee\rangle$.
	\end{lemma}
	
	\begin{proof}
		We have $A_\nu(\exp(z\rho^\vee))=\sum_w\varepsilon(w)e^{z\langle w\nu,\rho^\vee\rangle}
		=\sum_w\varepsilon(w)e^{z\langle\nu,w^{-1}\rho^\vee\rangle}$. This is the alternating sum
		$\sum_w\varepsilon(w)e^{w\rho^\vee}$ for the dual root system $\Phi^\vee$, whose Weyl vector is
		$\rho^\vee$, evaluated at the point $z\nu$; by the Weyl denominator formula for $\Phi^\vee$
		it equals $\prod_{\alpha>0}(e^{z\langle\nu,\alpha^\vee\rangle/2}-e^{-z\langle\nu,\alpha^\vee\rangle/2})$.
		For the second statement divide the formula for $\nu=\lambda+\rho$ by the one for
		$\nu=\rho$.
	\end{proof}
	
	\subsection{Torsion elements and Kac coordinates}
	Every element of finite order of $T$ has the form $t=\exp(2\pi ix)$ with
	$x\in Q^\vee\otimes\Q$, and then $\mu(t)=e^{2\pi i\langle\mu,x\rangle}$ for $\mu\in P$. Since $G$
	is simply connected, $Z_G(t)$ is connected (Steinberg~\cite{St}); its root system is
	$\Phi_t=\{\alpha:\alpha(t)=1\}$ and its Weyl group $W_t=W(\Phi_t)$ is the stabilizer of $t$ in
	$W$. Two elements of $T$ are conjugate in $G$ if and only if they are conjugate under $W$.
	
	Let $\theta=\sum m_i\alpha_i$ be the highest root, $m_0=1$ and $\alpha_0=-\theta$. By
	Kac~\cite[Ch.~8]{Kac} (see also~\cite{Re1}), the conjugacy classes of elements of order
	dividing $m$ in the adjoint group $G_{\mathrm{ad}}$ correspond to the tuples
	$(s_0;s_1,\dots,s_n)$ of non-negative integers with $s_0+\sum_{i\ge1}m_is_i=m$, modulo the
	symmetries of the extended Dynkin diagram that come from the centre; the element is the image
	of $\exp(2\pi ix)$ with $x=\frac1m\sum_{i\ge1}s_i\vp_i^\vee$, and a simple system of $\Phi_t$ is
	$\{\alpha_i:0\le i\le n,\ s_i=0\}$. The marks are listed in Table~\ref{tab:marks}.
	
	\begin{table}[ht]
		\centering
		\small
		\renewcommand{\arraystretch}{1.12}
		\begin{tabular}{@{}lllcc@{}}
			\toprule
			$G$ & highest root $\theta$ & marks $(m_0;m_1,\dots,m_n)$ & $|Z(G)|$ & $|W|$\\
			\midrule
			$G_2$ & $3\alpha_1+2\alpha_2$ & $(1;3,2)$ & 1 & 12\\
			$F_4$ & $2\alpha_1+3\alpha_2+4\alpha_3+2\alpha_4$ & $(1;2,3,4,2)$ & 1 & 1152\\
			$E_6$ & $\alpha_1+2\alpha_2+2\alpha_3+3\alpha_4+2\alpha_5+\alpha_6$ & $(1;1,2,2,3,2,1)$ & 3 &
			51840\\
			$E_7$ & $2\alpha_1+2\alpha_2+3\alpha_3+4\alpha_4+3\alpha_5+2\alpha_6+\alpha_7$ &
			$(1;2,2,3,4,3,2,1)$ & 2 & 2903040\\
			$E_8$ & $2\alpha_1+3\alpha_2+4\alpha_3+6\alpha_4+5\alpha_5+4\alpha_6+3\alpha_7+2\alpha_8$ &
			$(1;2,3,4,6,5,4,3,2)$ & 1 & 696729600\\
			\bottomrule
		\end{tabular}
		\medskip
		\caption{Highest roots and marks in Bourbaki's labelling. For $G_2$ the root $\alpha_1$ is
			short; for $F_4$ the roots $\alpha_3,\alpha_4$ are short.}
		\label{tab:marks}
	\end{table}
	
	\subsection{The dual group and residues modulo \texorpdfstring{$mP$}{mP}}
	Let $\Ga$ be the Langlands dual group, with maximal torus $\widehat T$ and
	$X_*(\widehat T)=P$; since $G$ is simply connected, $\Ga$ is adjoint, with root system
	$\Phi^\vee$. Fix $m\ge2$ and $\zeta=e^{2\pi i/m}$. For $\nu\in P$ put $\hat s_\nu=\nu(\zeta)
	\in\widehat T$. The root $\beta^\vee$ of $\Ga$ takes the value $\zeta^{\langle\nu,\beta^\vee\rangle}$
	at $\hat s_\nu$, so the identity component of $Z_{\Ga}(\hat s_\nu)$ has root system
	$\{\beta^\vee:\beta\in B_\nu\}$ with
	\[
	B_\nu=\{\beta\in\Phi:\ m\mid\langle\nu,\beta^\vee\rangle\}.
	\]
	We have $\hat s_\nu=\hat s_{\nu'}$ if and only if $\nu\equiv\nu'\pmod{mP}$, and $\hat s_\nu$,
	$\hat s_{\nu'}$ are conjugate if and only if the residues of $\nu,\nu'$ in $P/mP$ lie in one
	$W$-orbit. The coroot subsystem $B_\nu^\vee$ is closed in $\Phi^\vee$.
	Its dual $B_\nu$ is a reflection subsystem of $\Phi$, possibly nonclosed
	as a set of roots, as the short $A_2$ in $G_2$ illustrates. We have
	$B_{u\nu}=uB_\nu$, and the $W$-orbits on $P/mP$ correspond to the conjugacy
	classes of elements of order dividing $m$ in $\widehat T\subset\Ga$, which are again given by
	Kac coordinates (for the dual extended diagram). The stabilizer of $\bar\nu$ in $W$ contains
	$W(B_\nu)$ but can be larger, because centralizers in the adjoint group $\Ga$ need not be
	connected.
	
	\subsection{Invariant and anti-invariant polynomials}
	Let $\Psi\subset\Phi$ be a reflection subsystem. By Chevalley's theorem, the algebra of
	$W(\Psi)$-invariant polynomial functions on $P\otimes\C$ is generated by the basic invariants
	of the simple components of $\Psi$ together with the linear forms that vanish on the span
	of $\Psi$. For a component of type $A_k$ with simple roots $\gamma_1,\dots,\gamma_k$ in
	chain order, define $x_1,\dots,x_{k+1}$ by $\sum x_j=0$ and $x_j-x_{j+1}=\langle\eta,
	\gamma_j^\vee\rangle$; the basic invariants are the power sums $p_2,\dots,p_{k+1}$ of the $x_j$.
	For a component of type $D_k$ one may take $p_2,p_4,\dots,p_{2k-2}$ and $e_k=x_1\cdots x_k$ in
	the usual coordinates.
	
	\begin{lemma}\label{lem:anti}
		Let $F$ be a polynomial function on $P\otimes\C$ with $F\circ s_\beta=-F$ for all
		$\beta\in\Psi$. Then $F=\prod_{\beta\in\Psi^+}\langle\cdot,\beta^\vee\rangle\cdot F_1$ with $F_1$ a
		$W(\Psi)$-invariant polynomial.
	\end{lemma}
	
	\begin{proof}
		$F$ vanishes on the reflecting hyperplane of each $\beta\in\Psi^+$, hence is divisible by the
		linear form $\langle\cdot,\beta^\vee\rangle$. Since $\Psi$ is reduced, these forms are pairwise
		non-proportional, hence pairwise coprime irreducible elements of the polynomial ring, and
		their product divides $F$. The product is $W(\Psi)$-anti-invariant, so the quotient is
		invariant.
	\end{proof}
	
	\subsection{Integer-valued polynomials}
	Let $\Zp$ be the localization of $\Z[\omega]$ at the prime $\pi=1-\omega$; it is a discrete
	valuation ring with residue field $\mathbb F_3$, and $\Zp=\Z_{(3)}+\Z_{(3)}\omega$. For
	$d\ge0$ put $\Delta_d=\{y\in\Z_{\ge0}^n:\ y_1+\dots+y_n\le d\}$.
	
	\begin{lemma}\label{lem:newton}
		Let $\mathfrak o$ be $\Zp$ or $\Z_{(2)}$, with fraction field $K$, and let
		$g\in K[y_1,\dots,y_n]$ have total degree at most $d$. If $g(y)\in\mathfrak o$ for all
		$y\in\Delta_d$, then $g(y)\in\mathfrak o$ for all $y\in\Z^n$. In particular, if $g$ vanishes on
		$\Delta_d$ then $g=0$.
	\end{lemma}
	
	\begin{proof}
		The polynomials $\binom yk=\prod_i\binom{y_i}{k_i}$, $k\in\Z_{\ge0}^n$ with $|k|\le d$, form a
		$K$-basis of the polynomials of degree at most $d$ and take integer values on $\Z^n$. Write
		$g=\sum_kc_k\binom yk$. By the inclusion--exclusion formula for iterated finite differences,
		\[
		c_k=\sum_{0\le j\le k}(-1)^{|k-j|}\binom kj\,g(j),
		\]
		and every $j\le k$ lies in $\Delta_d$. Hence $c_k\in\mathfrak o$, and $g(\Z^n)\subset\mathfrak o$.
		If $g$ vanishes on $\Delta_d$, all $c_k$ vanish.
	\end{proof}
	
	\subsection{Products of linear forms and plane curves}
	
	\begin{lemma}\label{lem:factor}
		Let $k$ be an algebraically closed field and $F\ne0$ a homogeneous polynomial of degree
		$d\ge2$ in three variables over $k$. If $F$ is a product of linear forms, then the plane
		curve $\{F=0\}\subset\mathbb P^2(k)$ is singular. More generally, if $\{F=0\}$ is smooth, then
		$F$ is irreducible.
	\end{lemma}
	
	\begin{proof}
		Suppose $F=F_1F_2$ with both factors of positive degree. If the two
		curves share a component, they meet along that component. Otherwise
		they meet by B\'ezout's theorem. At any common point all three partial
		derivatives of $F$ vanish by the product rule. This proves both assertions.
	\end{proof}
	
	For the higher-degree polynomials it will suffice to find a smooth plane
	section after reduction modulo a suitable prime.
	
	\begin{lemma}\label{lem:modp}
		Let $F\in\Z[\omega][y_1,\dots,y_n]$ be homogeneous of degree $d\ge2$. Let $p\equiv1\pmod 3$
		be a prime and $\mathfrak p$ a prime of $\Z[\omega]$ above $p$, so that
		$\Z[\omega]/\mathfrak p=\mathbb F_p$. Let $u_1,u_2,u_3\in\Z^n$, and let $\bar F_V\in\mathbb F_p[X,Y,Z]$ be
		the reduction modulo $\mathfrak p$ of $F(Xu_1+Yu_2+Zu_3)$. Suppose that $\bar F_V=\bar L\cdot\bar H$,
		where $\bar L$ is a (possibly empty) product of linear forms and $\bar H$ is homogeneous of degree
		at least $2$ and defines a smooth curve in $\mathbb P^2(\overline{\mathbb F}_p)$. Then $F$ is not a
		constant multiple of a product of linear forms over $\C$.
	\end{lemma}
	
	\begin{proof}
		Suppose $F=c\prod_i\ell_i$ with $\ell_i$ linear over $\C$. Since $F$ has algebraic
		coefficients and irreducible polynomials over $\overline\Q$ stay irreducible over $\C$, we may
		take $c$ and the $\ell_i$ with coefficients in a number field $K\supset\Q(\omega)$. Let $\mathfrak P$
		be a prime of $K$ above $\mathfrak p$, and scale each $\ell_i$ so that its coefficients are
		$\mathfrak P$-integral and one of them is a $\mathfrak P$-unit. Since $\bar F_V\ne0$, some coefficient
		of $F$ is a $\mathfrak p$-unit, and Gauss's lemma over the discrete valuation ring
		$\mathcal O_{K,\mathfrak P}$ shows that $c$ is a $\mathfrak P$-unit. Reducing modulo $\mathfrak P$ gives
		$\bar F=\bar c\prod_i\bar\ell_i$ over the residue field of $\mathfrak P$, a finite extension of
		$\mathbb F_p$, with each $\bar\ell_i$ a non-zero linear form. Restricting to the plane spanned by
		$u_1,u_2,u_3$ shows that $\bar F_V$ is a product of linear forms over $\overline{\mathbb F}_p$. By unique
		factorization in $\overline{\mathbb F}_p[X,Y,Z]$ the factor $\bar H$, which is irreducible by
		Lemma~\ref{lem:factor}, would then be linear, contradicting $\deg\bar H\ge2$.
	\end{proof}
	
	\begin{remark}[Checking smoothness]\label{rem:smoothcheck}
		To verify that a ternary form $\bar H$ of degree $e<p$ over $\mathbb F_p$ defines a smooth curve,
		we cover $\mathbb P^2$ by the charts $Z\ne0$ and $Y\ne0$ and the point $(1:0:0)$. In the chart
		$Z=1$, by Euler's identity a singular point is a common zero of $h=\bar H(x,y,1)$, $h_x$ and
		$h_y$. The first coordinate $x_0$ of any common zero $(x_0,y_0)$ is a root of both resultants
		$R_1(x)=\operatorname{Res}_y(h,h_x)$ and $R_2(x)=\operatorname{Res}_y(h,h_y)$, since these lie in the
		ideals generated by the respective pairs; hence $\gcd(R_1,R_2)=1$ excludes singular points in
		the chart. The program \texttt{planes.py} uses the resultant and gcd routines
        in \texttt{python-flint} over $\mathbb F_p$. The chart $Y=1$ is treated in the
		same way, and at $(1:0:0)$ one checks that one of $\partial_X\bar H,\partial_Y\bar H,
		\partial_Z\bar H$, that is, of the coefficients of $X^e$, $X^{e-1}Y$, $X^{e-1}Z$, is non-zero.
	\end{remark}
	
\section{Conjugacy classes of adjoint order three}\label{sec:notation}
	
	\subsection{Notation}
	Let $T\subset G$ be a maximal torus, $\Phi$ the root system with positive roots $\Phi^+$
	and simple roots $\alpha_1,\dots,\alpha_n$ (Bourbaki's labelling), $W$ the Weyl group and
	$\varepsilon(w)=\det(w)$. We write $\alpha^\vee$ for coroots, $P$ for the weight lattice
	with basis $\vp_1,\dots,\vp_n$, $Q$ for the root lattice, $Q^\vee=X_*(T)$ for the coroot
	lattice and $\vp_i^\vee$ for the fundamental coweights. An element of finite order of $T$
	is $t=\exp(2\pi ix)$ with $x\in Q^\vee\otimes\Q$, and $\mu(t)=e^{2\pi i\langle\mu,x\rangle}$.
	For $t\in T$ let $\Phi_t=\{\alpha:\alpha(t)=1\}$, $\Phi_t^+=\Phi_t\cap\Phi^+$,
	$W_t=W(\Phi_t)$, $\rho_t$ the half sum of $\Phi_t^+$ and
	\[
	P_t(\eta)=\prod_{\beta\in\Phi_t^+}\langle\eta,\beta^\vee\rangle,\qquad
	D_t(\eta)=P_t(\eta)/P_t(\rho_t).
	\]
	Since $G$ is simply connected, $Z_G(t)$ is connected~\cite{St} with root system $\Phi_t$.
	We put $\omega=e^{2\pi i/3}$ and $\pi=1-\omega$, a prime of $\Z[\omega]$ above $3$ with
	$\pi^2=-3\omega$; $\Zp$ denotes the localization of $\Z[\omega]$ at $\pi$, and $v_\pi$ the
	corresponding valuation.
	
	\subsection{The classes}
Let $m_i$ be the coefficient of $\alpha_i$ in the highest root.
By Kac's classification~\cite[Ch.~8]{Kac} (see also~\cite{Re1}), the
conjugacy classes of elements of order $3$ in the adjoint group correspond
to tuples $(s_0;s_1,\dots,s_n)$ of nonnegative integers satisfying
$s_0+\sum m_is_i=3$ and $\gcd(s_i)=1$. We identify tuples related by
a symmetry of the extended Dynkin diagram induced by the centre.
The nodes with $s_i=0$ give the Dynkin diagram of the root system of
the centralizer.
	
	\begin{table}[ht]
		\centering
		\renewcommand{\arraystretch}{1.12}
		\begin{tabular}{@{}llllccr@{}}
			\toprule
			$G$ & class (type of $\Phi_t$) & Kac coordinates & $|\Phi_t^+|$ & $|W/W_t|$ & $\ord(t)$ &
			$\chi_{\mathrm{adj}}(t)$\\
			\midrule
			$G_2$ & $C_3=\tilde A_1T_1$ & $(1;0,1)$ & 1 & 6 & 3 & $-1$\\
			& $A_2$ & $(0;1,0)$ & 3 & 2 & 3 & 5\\
			\midrule
			$F_4$ & $C_3=A_2\tilde A_2$ & $(0;0,1,0,0)$ & 6 & 32 & 3 & $-2$\\
			& $B_3T_1$ & $(1;0,0,0,1)$ & 9 & 24 & 3 & 7\\
			& $C_3T_1$ & $(1;1,0,0,0)$ & 9 & 24 & 3 & 7\\
			\midrule
			$E_6$ & $C_3=3A_2$ & $s_4=1$ & 9 & 240 & 3 & $-3$\\
			& $A_4A_1T_1$ & $s_3=s_6=1$ & 11 & 216 & 9 & 3\\
			& $D_4T_2$ & $s_0=s_1=s_6=1$ & 12 & 270 & 3 & 6\\
			& $A_5T_1$ & $s_5=s_6=1$ & 15 & 72 & 3 & 15\\
			& $D_5T_1$ & $s_1=1,\ s_6=2$ & 20 & 27 & 9 & 30\\
			\midrule
			$E_7$ & $C_3=A_5A_2$ & $s_3=1$ & 18 & 672 & 3 & $-2$\\
			& $A_6T_1$ & $s_2=s_7=1$ & 21 & 576 & 3 & 7\\
			& $D_5A_1T_1$ & $s_0=s_6=1$ & 21 & 756 & 3 & 7\\
			& $D_6T_1$ & $s_0=s_1=1$ & 30 & 126 & 3 & 34\\
			& $E_6T_1$ & $s_0=1,\ s_7=2$ & 36 & 56 & 3 & 52\\
			\midrule
			$E_8$ & $C_3=A_8$ & $s_2=1$ & 36 & 1920 & 3 & $-4$\\
			& $E_6A_2$ & $s_7=1$ & 39 & 2240 & 3 & 5\\
			& $D_7T_1$ & $s_0=s_1=1$ & 42 & 2160 & 3 & 14\\
			& $E_7T_1$ & $s_0=s_8=1$ & 63 & 240 & 3 & 77\\
			\bottomrule
		\end{tabular}
		\medskip
		\caption{Elements of $G$ whose image in $G_{\mathrm{ad}}$ has order $3$, up to the centre
			and inversion. Unlisted $s_i$ are $0$. The $E_7$ representative is the
			order-three lift. The last column gives the ordinary adjoint trace
			$\dim\mathfrak k-\frac12\dim\mathfrak p$, where $\mathfrak k$ is the fixed
			algebra and $\mathfrak p$ is the sum of the other two eigenspaces.}
		\label{tab:classes}
	\end{table}
	
	\begin{proposition}\label{prop:classes}
		Up to conjugacy, multiplication by the centre and $t\mapsto t^{-1}$, the elements of
		Table~\ref{tab:classes} are all the elements of $G$ whose image in $G_{\mathrm{ad}}$ has
		order $3$. For $G_2$, $F_4$, $E_7$ and $E_8$ every such class contains an element of
		order $3$. For $E_6$ the lifts of the classes $A_4A_1T_1$ and $D_5T_1$ have order $9$.
	\end{proposition}
	
	\begin{proof}
		We list the Kac coordinates of order $3$ and read off the centralizers
		from the extended Dynkin diagram. We identify points related by the
		action of the centre or by the opposition involution, which corresponds
		to inversion. It remains to determine the orders of the lifts.
		Since the image of $t$ has order $3$, we have $t^3\in Z(G)$.
		In type $E_7$ the centre is $\{1,z\}$ of order $2$, so one of
		$t,tz$ has order $3$. For $E_6$, $Z(G)$ has order $3$ and $(tc)^3=t^3$ for $c\in Z(G)$;
		writing $t=\exp(2\pi ix)$ with $x=\frac13\sum s_i\vp_i^\vee$, one has $t^3=1$ if and only
		if $\sum s_i\vp_i^\vee\in Q^\vee$. The classes of the fundamental coweights
		in $P^\vee/Q^\vee\simeq\Z/3\Z$ are $(1,0,-1,0,1,-1)$ with the first as
		generator, by the Cartan relations. The two nonzero cases in the table
		are $A_4A_1T_1$ and $D_5T_1$.
	\end{proof}
	
	\begin{remark}[No outer elements of order $3$]\label{rem:outer}
		In~\cite{KarE} we also consider elements of the non-identity component of
		$G\rtimes\mathrm{Out}(G)$. For elements of order $3$ nothing new arises: $\mathrm{Out}(G)$
		is trivial for $G_2$, $F_4$, $E_7$, $E_8$ and has order $2$ for $E_6$, so an element
		$g\sigma$ with $\sigma\ne1$ maps to an element of order $2$ in $\mathrm{Out}(G)$, and the order
		of $g\sigma$, and of its image in $G_{\mathrm{ad}}\rtimes\mathrm{Out}(G)$, is even. Hence
		Table~\ref{tab:classes} accounts for all automorphisms of order $3$ of the Lie algebra
		$\mathfrak g$. (Among simple types, outer automorphisms of order $3$ occur only for $D_4$.)
	\end{remark}
	
	\begin{lemma}\label{lem:values}
		Let $t$ be one of the elements of Table~\ref{tab:classes}.
		\begin{enumerate}
			\item $\chi^\circ_\lambda(t)=\lambda(t)^{-1}\chi_\lambda(t)$ lies in $\Z[\omega]$; if
			$t^3=1$ then $\lambda(t)$ is a cube root of unity, so $\chi_\lambda(t)\in\Z[\omega]$.
			\item For $G_2$, $F_4$, $E_7$ and $E_8$, $\chi_\lambda(t)\in\Z$.
		\end{enumerate}
	\end{lemma}
	
	\begin{proof}
		Every weight $\mu$ of $V_\lambda$ satisfies $\mu-\lambda\in Q$, and $\beta(t)$ is a cube
		root of unity for every root $\beta$, so $\mu(t)\in\lambda(t)\Z[\omega]$. For~(2),
		$w_0=-1$ in $W$, so $t$ is conjugate to $t^{-1}$ and $\chi_\lambda(t)$ is real, and
		$\Z[\omega]\cap\mathbb R=\Z$.
	\end{proof}
	
	\section{The Weyl character formula at singular elements}\label{sec:singular}
	
	For $t\in T$ and $\nu\in P$ put
	\[
	N_t(\nu)=\sum_{w\in W}\varepsilon(w)\,(w\nu)(t)\,P_t(w\nu).
	\]
	
	\begin{proposition}\label{prop:singular}
		For every $t\in T$, $N_t(\rho)\ne0$ and $\chi_\lambda(t)=N_t(\lambda+\rho)/N_t(\rho)$.
		Moreover $N_t(u\nu)=\varepsilon(u)N_t(\nu)$ for all $u\in W$ and $\nu\in P$.
	\end{proposition}
	
	\begin{proof}
		The proof for simply laced groups in~\cite[Proposition~4.1, Lemma~4.2]{KarE}
		works for all root lengths. Choose $H$ in the Lie algebra $\mathfrak t$ of $T$ with
		$\langle\alpha,H\rangle\ne0$ for all roots, and put $x_s=t\exp(sH)$ for $s\in\C$. Then
		\[
		A_\nu(x_s)=\sum_{k\ge0}\frac{s^k}{k!}\,p_k(H),\qquad
		p_k(H)=\sum_{w\in W}\varepsilon(w)\,(w\nu)(t)\,\langle w\nu,H\rangle^k .
		\]
		For $u\in W_t$ we have $(u\eta)(t)=\eta(u^{-1}tu)=\eta(t)$; substituting $w\mapsto uw$ shows
		$p_k(u^{-1}H)=\varepsilon(u)p_k(H)$. Thus $p_k$ is a $W_t$-anti-invariant polynomial in $H$ of
		degree $k$, hence divisible by $\pi_t(H)=\prod_{\beta\in\Phi_t^+}\langle\beta,H\rangle$ (the
		analogue of Lemma~\ref{lem:anti} on $\mathfrak t$), and $p_k=0$ for $k<N=|\Phi_t^+|$. For
		$k=N$ we group $W$ into right cosets $W_tr$ and use the identity
		\[
		\sum_{u\in W_t}\varepsilon(u)\langle u\eta,H\rangle^N=N!\,\pi_t(H)\,D_t(\eta)\qquad
		(\eta\in P\otimes\C),
		\]
		where $D_t=D_{\Phi_t}$. Indeed, both sides are anti-invariant under $W_t$ in $\eta$ and in
		$H$ and homogeneous of degree $N$ in each, so by Lemma~\ref{lem:anti} each is a constant
		multiple of $\pi_t(H)P_t(\eta)$; and at $\eta=\rho_t$ the left side is $N!$ times the
		degree-$N$ part of $\sum_u\varepsilon(u)e^{\langle u\rho_t,H\rangle}=\prod_{\beta\in\Phi_t^+}
		2\sinh(\langle\beta,H\rangle/2)$, that is $N!\,\pi_t(H)$. This gives
		\[
		A_\nu(x_s)=\frac{s^N\pi_t(H)}{|W_t|\,P_t(\rho_t)}\,N_t(\nu)+O(s^{N+1}).
		\]
		On the other hand $A_\rho(x_s)=e^{\rho}(x_s)\prod_{\alpha>0}(1-e^{-\alpha}(x_s))$, and exactly
		$N$ factors vanish at $s=0$, each to first order, so $A_\rho(x_s)$ vanishes to order
		exactly $N$; hence $N_t(\rho)\ne0$. Since $\chi_\lambda$ is continuous,
		$\chi_\lambda(t)=\lim_{s\to0}A_{\lambda+\rho}(x_s)/A_\rho(x_s)=N_t(\lambda+\rho)/N_t(\rho)$.
		Finally $N_t(u\nu)=\varepsilon(u)N_t(\nu)$ follows by substituting $w\mapsto wu^{-1}$.
	\end{proof}
	
	\begin{proposition}\label{prop:coset}
		Let $t$ be one of the elements of Table~\ref{tab:classes}. Then
		\[
		\chi_\lambda(t)=\frac{\sum_{r\in W_t\backslash W}\varepsilon(r)\,(r\nu-\rho)(t)\,D_t(r\nu)}
		{\prod_{\alpha\in\Phi^+\setminus\Phi_t^+}\bigl(1-\alpha(t)^{-1}\bigr)},
		\]
		where $r$ runs over representatives of the right cosets of $W_t$. The denominator is a
		nonzero element of $\Z[\omega]$.
	\end{proposition}
	
	\begin{proof}
		We continue with the notation of the proof of Proposition~\ref{prop:singular}. For
		$\alpha\in\Phi^+\setminus\Phi_t^+$ the factor $1-e^{-\alpha}(x_s)$ tends to $1-\alpha(t)^{-1}\ne0$,
		and for $\alpha\in\Phi_t^+$ it equals $s\langle\alpha,H\rangle+O(s^2)$. Hence
		\[
		A_\rho(x_s)=\rho(t)\prod_{\alpha\in\Phi^+\setminus\Phi_t^+}\bigl(1-\alpha(t)^{-1}\bigr)\,
		s^N\pi_t(H)+O(s^{N+1}).
		\]
		On the other hand, grouping $W$ into cosets as before,
		$N_t(\nu)=|W_t|\sum_{r\in W_t\backslash W}\varepsilon(r)(r\nu)(t)P_t(r\nu)$, since
		$(ur\nu)(t)=(r\nu)(t)$ and $\varepsilon(ur)P_t(ur\nu)=\varepsilon(r)P_t(r\nu)$ for $u\in W_t$. Dividing
		the leading terms and writing $(r\nu)(t)/\rho(t)=(r\nu-\rho)(t)$ gives the formula. The
		denominator lies in $\Z[\omega]$ because every $\alpha(t)$ is a cube root of unity.
	\end{proof}
	
	The number of terms is $|W/W_t|$, at most $2240$ (Table~\ref{tab:classes}). Writing
	$(r\nu-\rho)(t)=\lambda(t)\,(r\nu-\nu)(t)$ with $r\nu-\nu\in Q$, the formula computes
	$\chi^\circ_\lambda(t)$ in $\Q(\omega)$.
	
	\section{Residues modulo \texorpdfstring{$3P$}{3P} and the dual group}\label{sec:residues}
	
	\begin{lemma}\label{lem:phase}
		Let $t^3\in Z(G)$. For $\nu,\mu\in P$ and $w\in W$,
		$\bigl(w(\nu+3\mu)\bigr)(t)=(w\nu)(t)\,\mu(t^3)$. For the representatives in
		Table~\ref{tab:classes} the multiplier is $1$ except possibly for the two
		order-nine lifts of $E_6$, for which it is a cube root of unity.
	\end{lemma}
	
	\begin{proof}
		$(3w\mu)(t)=(w\mu)(t^3)=\mu(t^3)$ since $t^3$ is central.
	\end{proof}
	
	Let $\Ga$ be the dual group, with maximal torus $\widehat T$ and $X_*(\widehat T)=P$. For
	$\nu\in P$ put $\hat s_\nu=\nu(\omega)\in\widehat T$; two such elements are conjugate if and
	only if the residues $\bar\nu\in P/3P$ lie in one $W$-orbit. The identity component of
	$Z_{\Ga}(\hat s_\nu)$ has roots $\beta^\vee$, $\beta\in B_\nu$, where
	$B_\nu=\{\beta\in\Phi:3\mid\langle\nu,\beta^\vee\rangle\}$; as a subsystem of $\Phi$ it is
	stable under its root reflections, depends only on $\bar\nu$, and $B_{u\nu}=uB_\nu$.
	
	\begin{proposition}\label{prop:orbits}
		The $W$-orbits on $P/3P$ and the types of $B_\nu$ are as in Table~\ref{tab:orbits}. For
		each orbit $\cO$ we fix the base point $\nu_\cO=\lambda_\cO+\rho$ listed there; it is the
		a lift with entries in $\{1,2,3\}$ minimizing $\dim V_{\nu_\cO-\rho}$ among
		such lifts in the orbit.
	\end{proposition}
	
	\begin{proof}
		$P/3P$ has $3^n$ elements; the orbits and the types are found by enumeration.
	\end{proof}
	
	\begin{table}[ht]
		\centering
		\small
		\renewcommand{\arraystretch}{1.08}
		\begin{tabular}{@{}llrcll@{}}
			\toprule
			$G$ & type of $B_\nu$ & $|\cO|$ & $|B_\nu^+|$ & $\lambda_\cO$ & $\dim V_{\lambda_\cO}$\\
			\midrule
			$G_2$ & $G_2$ & 1 & 6 & $(2,2)$ & 729\\
			& $\tilde A_2$ & 2 & 3 & $(2,0)$ & 27\\
			& $A_1T_1$ & 6 & 1 & $(0,0)$ & 1\\
			\midrule
			$F_4$ & $F_4$ & 1 & 24 & $(2,2,2,2)$ & $3^{24}$\\
			& $B_3T_1$ & 24 & 9 & $(2,0,0,0)$ & 1053\\
			& $C_3T_1$ & 24 & 9 & $(0,0,0,2)$ & 324\\
			& $A_2\tilde A_2$ & 32 & 6 & $0$ & 1\\
			\midrule
			$E_6$ & $E_6$ & 1 & 36 & $(2,2,2,2,2,2)$ & $3^{36}$\\
			& $D_5T_1$ & 27 & 20 & $(1,2,0,1,0,2)$ & 2611501074\\
			& $D_5T_1'$ & 27 & 20 & $(2,2,0,1,0,1)$ & 2611501074\\
			& $A_5T_1$ & 72 & 15 & $(2,0,0,0,0,2)$ & 85293\\
			& $D_4T_2$ & 90 & 12 & $(0,2,0,0,0,0)$ & 2430\\
			& $A_4A_1T_1$ & 216 & 11 & $(1,0,0,0,0,0)$ & 27\\
			& $A_4A_1T_1'$ & 216 & 11 & $(0,0,0,0,0,1)$ & 27\\
			& $3A_2$ & 80 & 9 & $0$ & 1\\
			\midrule
			$E_7$ & $E_7$ & 1 & 63 & $(2,\dots,2)$ & $3^{63}$\\
			& $E_6T_1$ & 56 & 36 & $(2,0,2,1,0,1,0)$ & 33940969546604175\\
			& $D_6T_1$ & 126 & 30 & $(2,0,0,0,0,2,2)$ & 395039758617\\
			& $D_5A_1T_1$ & 756 & 21 & $(2,0,0,0,0,0,0)$ & 7371\\
			& $A_6T_1$ & 576 & 21 & $(0,0,0,0,0,1,0)$ & 1539\\
			& $A_5A_2$ & 672 & 18 & $0$ & 1\\
			\midrule
			$E_8$ & $E_8$ & 1 & 120 & $(2,\dots,2)$ & $3^{120}$\\
			& $E_7T_1$ & 240 & 63 & $(2,0,0,0,0,2,2,2)$ & $412922274225550693301119500$\\
			& $D_7T_1$ & 2160 & 42 & $(2,0,0,0,0,0,0,0)$ & 4881384\\
			& $E_6A_2$ & 2240 & 39 & $(0,0,0,0,0,0,0,2)$ & 27000\\
			& $A_8$ & 1920 & 36 & $0$ & 1\\
			\bottomrule
		\end{tabular}
		\medskip
		\caption{$W$-orbits on $P/3P$. Types are those of $B_\nu$ as a subsystem of $\Phi$ (a
			tilde marks short roots); the orbit of $\nu\in3P$ has $B_\nu=\Phi$. For $E_6$ the two
			orbits of each of the types $D_5T_1$ and $A_4A_1T_1$ are exchanged by the diagram
			automorphism. The orbit of $\rho$ is the last one in each group.}
		\label{tab:orbits}
	\end{table}
	
	\section{The reduction theorem}\label{sec:reduction}
Reeder~\cite[Proposition~2.1]{Re2} treats vanishing and equality of
degrees on cosets of the root lattice. On a coset of $3P$, translation
by $3\mu$ introduces the multiplier of Lemma~\ref{lem:phase}.
Once we remove it, division by the coroot forms gives an invariant
polynomial whose degree we can read off from the two centralizers.
	\begin{theorem}\label{thm:reduction}
		Let $t^3\in Z(G)$, $\nu_0\in P$ and $B=B_{\nu_0}$. There is a polynomial function $F$ on
		$P\otimes\C$, of degree at most $|\Phi_t^+|-|B^+|$, such that
		\[
		N_t(\nu_0+3\mu)=\mu(t^3)\prod_{\beta\in B^+}\langle\nu_0+3\mu,\beta^\vee\rangle\cdot
		F(\nu_0+3\mu)\qquad\text{for all }\mu\in P,
		\]
		and $F$ is invariant under $W(B)$. In particular $N_t=0$ on $\nu_0+3P$ if
		$|B^+|>|\Phi_t^+|$, and $F$ is a constant if $|B^+|=|\Phi_t^+|$.
	\end{theorem}
	
	\begin{proof}
		(The case $m=2$ is~\cite[Theorem~6.1]{KarE}.) By Lemma~\ref{lem:phase},
		$N_t(\nu_0+3\mu)=\mu(t^3)\,G(\nu_0+3\mu)$ with
		\[
		G(\eta)=\sum_{w\in W}\varepsilon(w)(w\nu_0)(t)P_t(w\eta),
		\]
		a polynomial function of degree at most $|\Phi_t^+|$ on $P\otimes\C$ (homogeneous of
		this degree, since $P_t$ is). Let $\beta\in B$ and $\nu=\nu_0+3\mu$. The integer
		$k=\langle\nu,\beta^\vee\rangle$ is divisible by $3$, so $s_\beta\nu=\nu-k\beta=\nu_0+3\mu'$
		with $\mu'=\mu-\frac k3\beta\in P$, and $\mu'(t^3)=\mu(t^3)\beta(t^3)^{-k/3}=\mu(t^3)$ because
		$t^3$ is central. Proposition~\ref{prop:singular} gives $N_t(s_\beta\nu)=-N_t(\nu)$, hence
		$G(s_\beta\nu)=-G(\nu)$ for all $\nu\in\nu_0+3P$. This coset is Zariski dense in
		$P\otimes\C$, so $G\circ s_\beta=-G$ identically. By Lemma~\ref{lem:anti},
		$G=\prod_{\beta\in B^+}\langle\cdot,\beta^\vee\rangle\cdot F$ with $F$ invariant under $W(B)$, and
		comparing degrees gives the bound; if it is negative, $G=0$.
	\end{proof}
	
	\begin{definition}\label{def:dlambda}
		Let $\cO$ be an orbit with base point $\nu_\cO$, $B_\cO=B_{\nu_\cO}$, $\rho_\cO$ the half sum
		of $B_\cO^+$ and $H_\cO$ the simply connected group with root system $B_\cO$. For $\lambda$
		dominant with $\bar\nu\in\cO$ choose $w\in W$ with $w\nu\in\nu_\cO+3P$ and $w\nu$ dominant
		for $B_\cO^+$, and put
		\[
		d_\lambda=\prod_{\beta\in B_\cO^+}\frac{\langle w\nu,\beta^\vee\rangle/3}
		{\langle\rho_\cO,\beta^\vee\rangle}=\dim V^{H_\cO}\bigl(\tfrac13w\nu-\rho_\cO\bigr).
		\]
	\end{definition}
	
	\begin{lemma}\label{lem:dlambda}
		In Definition~\ref{def:dlambda} such a $w$ exists, $\frac13w\nu-\rho_\cO$ is a dominant
		integral weight for $H_\cO$, and $d_\lambda$ is the dimension of the corresponding irreducible
		representation. The formulas below, which are derived from the identity
		$N_t(\nu)=\varepsilon(w)N_t(w\nu)$ valid for every $w\in W$, hold for every admissible
		choice of $w$.
	\end{lemma}
	
	\begin{proof}
		Since $\bar\nu\in\cO$ there is $w_1$ with $w_1\nu\in\nu_\cO+3P$. The group $W(B_\cO)$
		preserves $\nu_\cO+3P$ (for $\beta\in B_\cO$ and $\eta\in\nu_\cO+3P$ the integer
		$\langle\eta,\beta^\vee\rangle$ is divisible by $3$), so composing with an element of $W(B_\cO)$ we may
		make $w\nu$ dominant for $B_\cO^+$; it is then regular, because $\nu$ is. For
		$\beta\in B_\cO$ the number $\langle w\nu,\beta^\vee\rangle$ is divisible by $3$, so $\frac13w\nu$
		is integral, regular and dominant for $B_\cO$, and $\frac13w\nu-\rho_\cO$ is dominant integral.
		Weyl's dimension formula now gives the stated product. For any admissible
		$w$, the sign in $N_t(\nu)=\varepsilon(w)N_t(w\nu)$ compensates for the
		change of representative.
	\end{proof}
	
	\section{The principal element}\label{sec:principal}
	
	\begin{theorem}\label{thm:principal}
		Let $C=\exp(2\pi i\rho^\vee/3)$ and let $\lambda$ be dominant. Put
		$n_\alpha=\langle\lambda+\rho,\alpha^\vee\rangle$ and $h_\alpha=\langle\rho,\alpha^\vee\rangle$.
		\begin{enumerate}
			\item If $\#\{\alpha>0:3\mid n_\alpha\}\ne\#\{\alpha>0:3\mid h_\alpha\}$, then
			$\chi_\lambda(C)=0$. Otherwise
			\[
			\chi_\lambda(C)=(-1)^{\sum_{\alpha>0}(\lfloor n_\alpha/3\rfloor-\lfloor h_\alpha/3\rfloor)}
			\;\frac{\prod_{\alpha>0,\ 3\mid n_\alpha}n_\alpha}{\prod_{\alpha>0,\ 3\mid h_\alpha}h_\alpha}.
			\]
			\item Equivalently, $\chi_\lambda(C)=0$ unless $\bar\nu$ lies in the orbit of $\rho$, and
			then $\chi_\lambda(C)=\pm d_\lambda/d_0$, where $d_\lambda$ is as in
			Definition~\ref{def:dlambda} for the orbit of $\rho$, and $d_0=1,3,3,3,9$ for
			$G_2,F_4,E_6,E_7,E_8$.
		\end{enumerate}
		For $G_2,F_4,E_6,E_8$ the element $C$ has order $3$ and is the class $C_3$ of
		Table~\ref{tab:classes}. For $E_7$, $C$ has order $6$, the element of order $3$ above its adjoint
		class is $Cz$, and $\chi_\lambda(Cz)=(-1)^{a_2+a_5+a_7}\chi_\lambda(C)$.
	\end{theorem}
	
	\begin{proof}
		For real $s$ let $x_s=\exp(2\pi is\rho^\vee)$. By Lemma~\ref{lem:principalspec} with
		$z=2\pi is$,
		\[
		A_\nu(x_s)=\sum_{w\in W}\varepsilon(w)e^{2\pi is\langle\nu,w\rho^\vee\rangle}
		=\prod_{\alpha>0}2i\sin\bigl(\pi s\langle\nu,\alpha^\vee\rangle\bigr),
		\]
		so $\chi_\lambda(x_s)=\prod_{\alpha>0}\sin(\pi sn_\alpha)/\sin(\pi sh_\alpha)$ when the
		denominator is nonzero. As $s\to\frac13$, for $n=3q+r$ with $r\in\{1,2\}$ we have
		$\sin(\pi n/3)=(-1)^q\frac{\sqrt3}2$, while for $3\mid n$,
		$\sin(\pi sn)=(-1)^{n/3}\pi n(s-\frac13)+O((s-\frac13)^3)$. The factors $\frac{\sqrt3}2$
		cancel when the numbers of vanishing factors agree; if the numerator has more vanishing
		factors the limit is $0$, and it cannot have fewer since $\chi_\lambda$ is continuous.
		This proves~(1). Part~(2) follows from Theorem~\ref{thm:reduction} as
		in~\cite[Theorem~7.1]{KarE}: the roots $\alpha$ with $3\mid h_\alpha$ form $B_\rho$, which has
		as many roots as $\Phi_C=\{\alpha:3\mid\langle\alpha,\rho^\vee\rangle\}$ because $\Phi$ and
		$\Phi^\vee$ have the same number of roots of each height (they need not coincide: for $G_2$,
		$\Phi_C^+=\{2\alpha_1+\alpha_2\}$ is short and $B_\rho^+=\{3\alpha_1+2\alpha_2\}$ is long); the orbit of $\rho$ is
		the only one with $|B_\nu|\le|\Phi_C|$ (Table~\ref{tab:orbits}), and
		$d_0$ is the value of $d_\lambda$ at $\lambda=0$. Finally $C^3=\exp(2\pi i\rho^\vee)$ is $1$
		unless $G=E_7$, where it is $z$, and $z$ acts on $V_\lambda$ by $(-1)^{a_2+a_5+a_7}$.
	\end{proof}
	
	\begin{remark}
		Part~(2) is the case $m=3$ of~\cite[Theorem~4.1]{NPP}. Part~(1) makes the sign explicit
		without choosing $w$. For $G_2$, $C$ is the element with centralizer $\tilde A_1T_1$ (the
		only positive root of height divisible by $3$ is the short root $2\alpha_1+\alpha_2$), and
		$\chi_\lambda(C)=0$ off the principal orbit. On that orbit the unique
		positive long root $\beta$ with $3\mid n_\beta$ gives $d_\lambda=n_\beta/3$
		and $\chi_\lambda(C)=\pm d_\lambda$.
	\end{remark}
	
	\section{Single-term regimes}\label{sec:single}
	
	\begin{theorem}\label{thm:single}
		Let $t$ be a class of Table~\ref{tab:classes} and $\cO$ an orbit with
		$|B_\cO^+|=|\Phi_t^+|$, with base point $\nu_\cO=\lambda_\cO+\rho$. For $\lambda$ dominant
		with $\bar\nu\in\cO$ and $w$ as in Definition~\ref{def:dlambda},
		\[
		\chi_\lambda(t)=\varepsilon(w)\,\mu(t^3)\,\kappa_{t,\cO}\,d_\lambda,\qquad
		\mu=\tfrac13(w\nu-\nu_\cO),\quad \kappa_{t,\cO}=\chi_{\lambda_\cO}(t)/d_{\lambda_\cO}.
		\]
		For $E_6$ at $A_4A_1T_1$ and $D_5T_1$ this reads
		$\chi^\circ_\lambda(t)=\varepsilon(w)\,(w\nu-\nu)(t)\,\kappa^\circ_{t,\cO}\,d_\lambda$ with
		$\kappa^\circ=\chi^\circ_{\lambda_\cO}(t)/d_{\lambda_\cO}$. The nonzero constants are given in
		Table~\ref{tab:kappa}. In the remaining cases with $|B_\cO^+|=|\Phi_t^+|$, namely
		\[
		G_2\colon A_2\text{ on }\tilde A_2;\quad F_4\colon B_3T_1\text{ on }C_3T_1,\
		C_3T_1\text{ on }B_3T_1;\quad E_7\colon A_6T_1\text{ on }D_5A_1T_1,\ D_5A_1T_1\text{ on }A_6T_1,
		\]
		the constant is $0$, so $\chi_\lambda(t)=0$ on the whole orbit.
	\end{theorem}
	
	\begin{proof}
		By Proposition~\ref{prop:singular} and Theorem~\ref{thm:reduction} with $\nu_0=\nu_\cO$,
		\[
		\chi_\lambda(t)=\frac{\varepsilon(w)N_t(w\nu)}{N_t(\rho)}=\varepsilon(w)\,\mu(t^3)\,
		\chi_{\lambda_\cO}(t)\prod_{\beta\in B_\cO^+}
		\frac{\langle w\nu,\beta^\vee\rangle}{\langle\nu_\cO,\beta^\vee\rangle},
		\]
		and the product is $d_\lambda/d_{\lambda_\cO}$. For the normalized value use
		$\mu(t^3)\lambda_\cO(t)\lambda(t)^{-1}=(w\nu-\nu)(t)$. The values
		$\chi_{\lambda_\cO}(t)$ were computed exactly with Proposition~\ref{prop:coset}
		(Section~\ref{sec:computations}).
	\end{proof}
	
	\begin{table}[ht]
		\centering
		\small
		\renewcommand{\arraystretch}{1.12}
		\begin{tabular}{@{}lllrrr@{}}
			\toprule
			$G$ & class $t$ & orbit $\cO$ & $\lambda_\cO$ & $d_{\lambda_\cO}$ & $\kappa_{t,\cO}$\\
			\midrule
			$G_2$ & $C_3$ & $A_1T_1$ & $0$ & 1 & $1$\\
			$F_4$ & $C_3$ & $A_2\tilde A_2$ & $0$ & 3 & $3^{-1}$\\
			& $B_3T_1$ & $B_3T_1$ & $(2,0,0,0)$ & 1 & $3^3$\\
			& $C_3T_1$ & $C_3T_1$ & $(0,0,0,2)$ & 1 & $3^3$\\
			$E_6$ & $C_3$ & $3A_2$ & $0$ & 3 & $3^{-1}$\\
			& $A_4A_1T_1$ & $A_4A_1T_1$ & $(1,0,0,0,0,0)$ & 1 & $\kappa^\circ=-3\omega$\\
			& & $A_4A_1T_1'$ & $(0,0,0,0,0,1)$ & 1 & $\kappa^\circ=-3$\\
			& $D_4T_2$ & $D_4T_2$ & $(0,2,0,0,0,0)$ & 1 & $3^3$\\
			& $A_5T_1$ & $A_5T_1$ & $(2,0,0,0,0,2)$ & 1 & $3^6$\\
			& $D_5T_1$ & $D_5T_1$ & $(1,2,0,1,0,2)$ & 1 & $\kappa^\circ=3^{13}\omega$\\
			& & $D_5T_1'$ & $(2,2,0,1,0,1)$ & 1 & $\kappa^\circ=3^{13}\omega^2$\\
			$E_7$ & $C_3$ & $A_5A_2$ & $0$ & 3 & $3^{-1}$\\
			& $A_6T_1$ & $A_6T_1$ & $(0,0,0,0,0,1,0)$ & 1 & $3^3$\\
			& $D_5A_1T_1$ & $D_5A_1T_1$ & $(2,0,0,0,0,0,0)$ & 1 & $3^3$\\
			& $D_6T_1$ & $D_6T_1$ & $(2,0,0,0,0,2,2)$ & 1 & $3^{15}$\\
			& $E_6T_1$ & $E_6T_1$ & $(2,0,2,1,0,1,0)$ & 1 & $3^{24}$\\
			$E_8$ & $C_3$ & $A_8$ & $0$ & 9 & $3^{-2}$\\
			& $E_6A_2$ & $E_6A_2$ & $(0,0,0,0,0,0,0,2)$ & 3 & $3^2$\\
			& $D_7T_1$ & $D_7T_1$ & $(2,0,0,0,0,0,0,0)$ & 1 & $3^6$\\
			& $E_7T_1$ & $E_7T_1$ & $(2,0,0,0,0,2,2,2)$ & 1 & $3^{36}$\\
			\bottomrule
		\end{tabular}
		\medskip
		\caption{Constants of Theorem~\ref{thm:single}. For $E_7$ the class $C_3$ is the element
			of order $3$, $Cz$ in the notation of Theorem~\ref{thm:principal}.}
		\label{tab:kappa}
	\end{table}
	
	\begin{remark}
		In all single-term cells $B_\cO$ and $\Phi_t$ are isomorphic as abstract root systems
		(for the principal class of $G_2$, $\Phi_t$ is spanned by a short root and $B_\cO$ by a long
		one). Conversely, equal numbers
		of roots do not force a single term: for $G_2$ the class $A_2$ (long roots) and the
		orbit $\tilde A_2$ (short roots) have equal counts but the constant vanishes, and for
		$E_7$ the types $A_6T_1$ and $D_5A_1T_1$ both have $21$ positive roots.
	\end{remark}
	
\section{Character formulas by conjugacy class and residue orbit}\label{sec:regimes}
	
	\begin{theorem}\label{thm:regimes}
		Table~\ref{tab:regimes} gives the character formula for each pair
		$(t,\cO)$. On $\cO$ the character either vanishes identically, has
		the single-term formula of Theorem~\ref{thm:single}, or belongs to
		an alternating regime $A_d$. In the last case the polynomial $F$ in
		Theorem~\ref{thm:reduction} has degree $d=|\Phi_t^+|-|B_\cO^+|$.
	\end{theorem}
	
	\begin{proof}
		Theorem~\ref{thm:reduction} gives the zeros with $|B_\cO^+|>|\Phi_t^+|$.
		Theorem~\ref{thm:single} accounts for the single terms and the entries
		$0^*$. To check an entry $0^{**}$, put $d=|\Phi_t^+|-|B_\cO^+|>0$ and
		write $\nu=\nu_\cO+3\mu$. After division by the product over $B_\cO^+$,
		the normalized character is a polynomial in $\mu$ of degree at most $d$.
		By Lemma~\ref{lem:newton} it suffices to check that it vanishes on
		$\Delta_d=\{\mu\in\Z_{\ge0}^n:\sum\mu_i\le d\}$.
		For $D_4T_2$ in $E_6$ we checked the seven points of $\Delta_1$ on each
		of the two orbits of type $A_4A_1T_1$. For $E_6T_1$ in $E_7$ we checked
		the $1716$ points of $\Delta_6$ on the orbit $D_6T_1$.
		For each entry $A_d$ the base value is nonzero
		(Section~\ref{sec:computations}).
	\end{proof}
	
	\begin{table}[ht]
		\centering
		\small
		\renewcommand{\arraystretch}{1.1}
		\begin{tabular}{@{}lcc@{\qquad}lccc@{}}
			\toprule
			$G_2$ & $C_3$ & $A_2$ & $F_4$ & $C_3$ & $B_3T_1$ & $C_3T_1$\\
			\midrule
			$G_2$ & 0 & 0 & $F_4$ & 0 & 0 & 0\\
			$\tilde A_2$ & 0 & $0^*$ & $B_3T_1$ & 0 & S & $0^*$\\
			$A_1T_1$ & S & $A_2$ & $C_3T_1$ & 0 & $0^*$ & S\\
			& & & $A_2\tilde A_2$ & S & $A_3$ & $A_3$\\
			\bottomrule
		\end{tabular}
		
		\medskip
		\begin{tabular}{@{}lccccc@{}}
			\toprule
			$E_6$ & $C_3$ & $A_4A_1T_1$ & $D_4T_2$ & $A_5T_1$ & $D_5T_1$\\
			\midrule
			$E_6$ & 0 & 0 & 0 & 0 & 0\\
			$D_5T_1$ ($\times2$) & 0 & 0 & 0 & 0 & S\\
			$A_5T_1$ & 0 & 0 & 0 & S & $A_5$\\
			$D_4T_2$ & 0 & 0 & S & $A_3$ & $A_8$\\
			$A_4A_1T_1$ ($\times2$) & 0 & S & $0^{**}$ & $A_4$ & $A_9$\\
			$3A_2$ & S & $A_2$ & $A_3$ & $A_6$ & $A_{11}$\\
			\bottomrule
		\end{tabular}
		
		\medskip
		\begin{tabular}{@{}lccccc@{}}
			\toprule
			$E_7$ & $C_3$ & $A_6T_1$ & $D_5A_1T_1$ & $D_6T_1$ & $E_6T_1$\\
			\midrule
			$E_7$ & 0 & 0 & 0 & 0 & 0\\
			$E_6T_1$ & 0 & 0 & 0 & 0 & S\\
			$D_6T_1$ & 0 & 0 & 0 & S & $0^{**}$\\
			$D_5A_1T_1$ & 0 & $0^*$ & S & $A_9$ & $A_{15}$\\
			$A_6T_1$ & 0 & S & $0^*$ & $A_9$ & $A_{15}$\\
			$A_5A_2$ & S & $A_3$ & $A_3$ & $A_{12}$ & $A_{18}$\\
			\bottomrule
		\end{tabular}
		
		\medskip
		\begin{tabular}{@{}lcccc@{}}
			\toprule
			$E_8$ & $C_3$ & $E_6A_2$ & $D_7T_1$ & $E_7T_1$\\
			\midrule
			$E_8$ & 0 & 0 & 0 & 0\\
			$E_7T_1$ & 0 & 0 & 0 & S\\
			$D_7T_1$ & 0 & 0 & S & $A_{21}$\\
			$E_6A_2$ & 0 & S & $A_3$ & $A_{24}$\\
			$A_8$ & S & $A_3$ & $A_6$ & $A_{27}$\\
			\bottomrule
		\end{tabular}
		\medskip
		\caption{Regimes: rows are residue orbits (type of $B_\nu$), columns are classes.
			$0$: $|B_\nu|>|\Phi_t|$; $0^*$: equal counts, constant $0$; $0^{**}$: vanishing
			polynomial; S: single term; $A_d$: alternating regime of degree $d$.}
		\label{tab:regimes}
	\end{table}
	
	\begin{remark}[An order on residue orbits]\label{rem:order}
		Identify the two diagram-conjugate orbits of each repeated type in $E_6$.
		Omit the zero residue and any type without a matched class. Order the
		remaining types by declaring $U\le V$ when the class matched to $V$
		has a nonzero value somewhere on $U$. Reading Table~\ref{tab:regimes}
		gives the following Hasse diagrams, with a singleton for $G_2$.
		\[
		F_4\colon A_2\tilde A_2\prec\{B_3,C_3\},\qquad
		E_6\colon 3A_2\prec\{A_4A_1,D_4\}\prec A_5\prec D_5,
		\]
		\[
		E_7\colon A_5A_2\prec\{A_6,D_5A_1\}\prec\{D_6,E_6\},\qquad
		E_8\colon A_8\prec E_6A_2\prec D_7\prec E_7,
		\]
		with incomparable elements in braces. If $\cO$ lies below $t$ then $|B_\cO|\le|\Phi_t|$,
		but the order is strictly finer: $A_4A_1$ ($11$ positive roots) is not below $D_4$
		($12$), and $D_6$ ($30$) is not below $E_6$ ($36$). For involutions only the principal orbit lies strictly
		below another class~\cite{KarE}. We do not know an intrinsic description of this order.
	\end{remark}
	
	\section{Alternating regimes}\label{sec:alternating}
	
	For a cell $A_d$ of Table~\ref{tab:regimes}, let $t_\cO$ denote the
	representative giving a nonzero single term on $\cO$. On the base coset
	$\nu=\nu_\cO+3\mu$ set
	\[
	 g_{t,\cO}(\nu)=\frac{h_\lambda(t)}{h_\lambda(t_\cO)},\qquad
	 b_{t,\cO}=g_{t,\cO}(\nu_\cO).
	\]
All $28$ base values $b_{t,\cO}$ are nonzero
(Section~\ref{sec:computations}). To see that $g_{t,\cO}$ is a polynomial,
consider the multiplier $\mu(t^3)$ in Theorem~\ref{thm:reduction}.
It equals $1$ for a lift of order three. For a lift of order nine,
$\lambda(t)^{-1}$ cancels this multiplier in $h_\lambda(t)$.
The common product of coroot forms then cancels in the ratio, leaving
a homogeneous $W(B_\cO)$-invariant polynomial of degree $d$. Its
	coefficients lie in $\Q(\omega)$ since, after we factor $\nu_\cO(t)$
	out of the alternating numerator, the exponents $w\nu_\cO-\nu_\cO$
	belong to $Q$.

	For the transport to the base coset let $\delta_t=1$ for order nine and
	$\delta_t=0$ for order three. Put $x=w\nu$ as in Definition~\ref{def:dlambda}
	and $u_t=(x-\nu)(t)^{\delta_t}$, a cube root of unity. The numerator
	transformation and Theorem~\ref{thm:single} give
	\begin{equation}\label{eq:reduced}
	 h_\lambda(t)=\frac{u_t}{u_{t_\cO}}\,g_{t,\cO}(x)\,h_\lambda(t_\cO)
	 =\varepsilon(w)u_t\,\frac{h_{\lambda_\cO}(t_\cO)}{d_{\lambda_\cO}}\,
	 d_\lambda\,g_{t,\cO}(x).
	\end{equation}
Multiplying by $\lambda(t)^{\delta_t}$ recovers the ordinary trace.
We therefore state product formulas for the normalized character on
a fixed coset and use~\eqref{eq:reduced} on the rest of the orbit.
	
	\subsection{Coordinates}
	For an $A_2$ component of $B_\cO$ with simple roots $\gamma_1,\gamma_2$ (in the order of
	Table~\ref{tab:chains}) put $a=\langle\nu,\gamma_1^\vee\rangle$, $b=\langle\nu,\gamma_2^\vee\rangle$
	and
	\[
	n(a,b)=a^2+ab+b^2,\qquad c(a,b)=(a-b)(2a+b)(a+2b).
	\]
	For an $A_k$ component with simple roots $\gamma_1,\dots,\gamma_k$ in chain order let
	$x_1,\dots,x_{k+1}$ with $\sum x_i=0$ and $x_j-x_{j+1}=\langle\nu,\gamma_j^\vee\rangle$, and
	$p_3=\sum x_j^3$; for $A_2$ one has $p_3=c(a,b)/9$.
	
	\begin{table}[ht]
		\centering
		\small
		\renewcommand{\arraystretch}{1.15}
		\begin{tabular}{@{}lll@{}}
			\toprule
			$G$, orbit & component & simple roots in order\\
			\midrule
			$G_2$, $A_1T_1$ & $A_1$ & $\theta=3\alpha_1+2\alpha_2$\\
			$F_4$, $A_2\tilde A_2$ & $A_2$ (long) & $\alpha_1+\alpha_2+2\alpha_3$, $\alpha_2+2\alpha_3+2\alpha_4$\\
			& $\tilde A_2$ (short) & $\alpha_2+\alpha_3$, $\alpha_1+\alpha_2+\alpha_3+\alpha_4$\\
			$E_6$, $3A_2$ & $P_1$ & $\alpha_3+\alpha_4+\alpha_5$, $\alpha_1+\alpha_2+\alpha_3+\alpha_4+\alpha_5+\alpha_6$\\
			& $P_2$ & $\alpha_2+\alpha_4+\alpha_5$, $\alpha_1+\alpha_3+\alpha_4$\\
			& $P_3$ & $\alpha_4+\alpha_5+\alpha_6$, $\alpha_2+\alpha_3+\alpha_4$\\
			$E_6$, $D_4T_2$ & centre & $z_1=n_1+n_5$, $z_2=n_3+n_6$\\
			$E_7$, $A_5A_2$ & $A_5$ & $\alpha_4+\alpha_5+\alpha_6$, $\alpha_2+\alpha_3+\alpha_4$,
			$\alpha_5+\alpha_6+\alpha_7$, $\alpha_1+\alpha_3+\alpha_4$, $\alpha_2+\alpha_4+\alpha_5$\\
			& $A_2$ & $\alpha_3+\alpha_4+\alpha_5$, $\alpha_1+\alpha_2+\alpha_3+\alpha_4+\alpha_5+\alpha_6$\\
			$E_8$, $A_8$ & $A_8$ & $\alpha_4+\alpha_5+\alpha_6$, $\alpha_2+\alpha_3+\alpha_4$,
			$\alpha_5+\alpha_6+\alpha_7$, $\alpha_1+\alpha_3+\alpha_4$,\\
			& & $\alpha_2+\alpha_4+\alpha_5$, $\alpha_6+\alpha_7+\alpha_8$, $\alpha_3+\alpha_4+\alpha_5$,
			$\alpha_1+\alpha_2+\alpha_3+\alpha_4+\alpha_5+\alpha_6$\\
			$E_8$, $E_6A_2$ & $A_2$ & $\alpha_3+\alpha_4+\alpha_5$, $\alpha_1+\alpha_2+\alpha_3+\alpha_4+\alpha_5+\alpha_6$\\
			\bottomrule
		\end{tabular}
		\medskip
		\caption{Coordinates used in Theorem~\ref{thm:formulas}, for the base points of
			Table~\ref{tab:orbits}. For $E_6$ on $D_4T_2$, $z_1,z_2$ are the $W(D_4)$-invariant
			linear forms, in terms of $n_i=\langle\nu,\alpha_i^\vee\rangle$.}
		\label{tab:chains}
	\end{table}
	
	\begin{theorem}\label{thm:formulas}
		In the alternating regimes of degree $d\le3$, the polynomial $g=g_{t,\cO}$
		of~\eqref{eq:reduced}, evaluated at $x=w\nu$ in the coordinates of
		Table~\ref{tab:chains}, is given in Table~\ref{tab:formulas}.
	\end{theorem}
	
	\begin{table}[ht]
		\centering
		\small
		\renewcommand{\arraystretch}{1.25}
		\begin{tabular}{@{}lllcl@{}}
			\toprule
			$G$ & class $t$ & orbit $\cO$ & $d$ & $g_{t,\cO}$\\
			\midrule
			$G_2$ & $A_2$ & $A_1T_1$ & 2 & $\tfrac12x_2(x_1+x_2)$\quad ($x_i=\langle x,\alpha_i^\vee\rangle$)\\
			$F_4$ & $B_3T_1$ & $A_2\tilde A_2$ & 3 & $\tfrac1{540}\bigl(c_{\mathrm{long}}-c_{\mathrm{short}}\bigr)$\\
			& $C_3T_1$ & $A_2\tilde A_2$ & 3 & $-\tfrac1{540}\bigl(c_{\mathrm{short}}+8c_{\mathrm{long}}\bigr)$\\
			$E_6$ & $A_4A_1T_1$ & $3A_2$ & 2 & $\tfrac1{36}\bigl(n_{P_1}+\omega\,n_{P_2}+\omega^2n_{P_3}\bigr)$
			\quad (for $\chi^\circ$)\\
			& $D_4T_2$ & $3A_2$ & 3 & $\tfrac1{540}\bigl(c_{P_2}-c_{P_1}-c_{P_3}\bigr)$\\
			& $A_5T_1$ & $D_4T_2$ & 3 & $\tfrac18z_1z_2(z_1+z_2)$\\
			$E_7$ & $A_6T_1$ & $A_5A_2$ & 3 & $\tfrac1{120}p_3(A_5)-\tfrac1{540}c(A_2)$\\
			& $D_5A_1T_1$ & $A_5A_2$ & 3 & $-\tfrac1{420}p_3(A_5)-\tfrac1{540}c(A_2)$\\
			$E_8$ & $E_6A_2$ & $A_8$ & 3 & $-\tfrac3{3080}p_3(A_8)$\\
			& $D_7T_1$ & $E_6A_2$ & 3 & $-\tfrac1{270}c(A_2)$\\
			\bottomrule
		\end{tabular}
		\medskip
		\caption{The polynomials of Theorem~\ref{thm:formulas}. In each case $g$ is homogeneous
			of degree $d$, and $g(\nu_\cO)=b_{t,\cO}$.}
		\label{tab:formulas}
	\end{table}
	
	\begin{proof}
		On the base coset, evaluate the coset numerator with its phases fixed at
		$\nu_\cO$ and divide by the product over $B_\cO^+$. The resulting polynomial
		is proportional to $g$, with constant determined by $b_{t,\cO}$. We expand
		in the homogeneous invariant monomials of degree $d$ using the coordinates
		of Table~\ref{tab:chains}. The dimensions of these spaces in table order are
		$2,2,2,3,3,6,2,2,1,1$. Indeed, one uses the basic invariants of each component
		and one linear form for each central direction. The exact full-rank evaluations
		of Section~\ref{sec:computations} give the displayed polynomials.
		For example, in the $A_8$ case the only monomial is $p_3$ and
		$p_3(\rho)=-3080/3$, so the base value $1$ fixes the coefficient.
	\end{proof}
	
\subsection{When does the character split into linear factors?}
	The dimension factor in~\eqref{eq:reduced} already splits into linear
	forms. On a fixed residue class the phase is constant, so it remains
	to decide whether $g_{t,\cO}$ splits over $\C$. A single smooth plane
	section suffices to rule this out. Indeed, by Lemma~\ref{lem:factor},
	if $F$ has degree at least two and splits into linear forms, then every
	plane section $\{F|_V=0\}$ with $F|_V\ne0$ is singular.
	
	\begin{proposition}\label{prop:factor}
		Consider the ten alternating regimes of Table~\ref{tab:formulas}.
		\begin{enumerate}
			\item In three of them the value factorizes: for $G_2$, $A_2$ on $A_1T_1$; for $E_6$,
			$A_5T_1$ on $D_4T_2$; for $E_8$, $D_7T_1$ on $E_6A_2$. There $g_{t,\cO}$ is a product of
			in $x=w\nu$, and~\eqref{eq:reduced} gives a product up to sign and a constant.
			\item In the other seven, namely $F_4$: $B_3T_1$ and $C_3T_1$ on $A_2\tilde A_2$; $E_6$:
			$A_4A_1T_1$ and $D_4T_2$ on $3A_2$; $E_7$: $A_6T_1$ and $D_5A_1T_1$ on $A_5A_2$; $E_8$:
			$E_6A_2$ on $A_8$, the polynomial $g_{t,\cO}$ is not a product of linear forms. Hence on
			these orbits $h_\lambda(t)$ is not a constant times a product of linear forms in
			$\nu$, and in particular not a constant times a Weyl dimension polynomial.
		\end{enumerate}
	\end{proposition}
	
	\begin{proof}
		(1) is read off from Table~\ref{tab:formulas}: $\frac12x_2(x_1+x_2)$, $\frac18z_1z_2(z_1+z_2)$
		and $c(a,b)=(a-b)(2a+b)(a+2b)$. For (2), the polynomials of Table~\ref{tab:formulas} are
		homogeneous. In the $E_6$ case with $t$ of type $A_4A_1T_1$ the six
		component labels are independent and, up to a nonzero scalar, the quadratic
		form has block diagonal matrix with the three
		nonsingular blocks $\zeta\bigl(\begin{smallmatrix}1&1/2\\1/2&1\end{smallmatrix}\bigr)$,
		$\zeta\in\{1,\omega,\omega^2\}$; it has rank $6$, while a product of two linear forms has rank
		at most two. For the cubic cases note that a squarefree binary cubic has
		gradient zero only at the origin. Thus the sum of two such cubics in disjoint
		variables, with nonzero coefficients, is irreducible. Indeed its projective
		hypersurface is smooth, whereas two positive-degree components would meet.
		This proves the claim for $F_4$ and, by setting one pair of labels to zero,
		for the cubic of $E_6$. For $E_7$ restrict the $A_5$ coordinates to
		$(u,v,-u-v,0,0,0)$, so that $p_3=-3uv(u+v)$, and keep the $A_2$ pair free.
		For $E_8$ take two disjoint triples of this form and three zero coordinates
		in $A_8$. These restrictions again give sums of squarefree binary cubics.
		A homogeneous factorization would restrict to one of the same degrees.
		Finally, on the base coset the normalized character is a nonzero scalar
		times the root product times $g$. Dominant points of this coset are Zariski
		dense, so unique factorization proves the assertion.
	\end{proof}
	
	\begin{remark}
		We interpret the three complete factorizations as dimensions below.
		For comparison, in the involution problem for $E_6,E_7,E_8$ the non-principal
		classes on the principal orbit admit no complete linear factorization
		\cite[Proposition~7.14]{KarE}.
	\end{remark}
	
	\subsection{\texorpdfstring{$G_2$}{G2}: a three-factor product formula}
The long root subgroups of $G_2(\C)$ generate a copy of $\SL_3(\C)$.
This subgroup is the centralizer of $t=\omega I$, the representative
of type $A_2$. We evaluate the character on a one-parameter family in
$\SL_3(\C)$ passing through $t$. Write $\Theta_{k,l}$ for the character
of highest weight $k\vp_1+l\vp_2$. Thus $\Theta_{1,0}$
	is the character of the $7$-dimensional representation and $\Theta_{0,1}$
	is the adjoint character.
	For positive integral $j$ and $jm\in\Z$ define
	\[
	 \Theta_m(y^j)=\frac{y^{j(m+1)}-y^{-j(m+1)}}{y^j-y^{-j}} .
	\]
	This convention fixes the parameter $y$ and avoids choices of fractional
	powers. When $m\in\Z_{\ge0}$ it gives the $\SL_2$ character of highest weight
	$m$ at $\mathrm{diag}(y^j,y^{-j})$.
	
	\begin{theorem}\label{thm:G2product}
		Let $y\in\C^\times$ and $g=\omega\cdot\mathrm{diag}(y^2,1,y^{-2})\in\SL_3(\C)\subset G_2(\C)$.
		Then, for all $k,l\ge0$,
		\[
		\Theta_{k,l}(g)=\varepsilon_k\;\Theta_l(y)\;\Theta_{\frac{k+l}2}(y^2)\;\Theta_{\frac{k+2l}3}(y^3),
		\qquad
		\varepsilon_k=\begin{cases}1,&k\equiv0\\-1,&k\equiv1\\0,&k\equiv2\end{cases}\pmod3,
		\]
		where the right-hand side is a Laurent polynomial in $y$ (extended by continuity where a
		denominator vanishes). In particular
		\[
		\Theta_{k,l}(\omega I)=\varepsilon_k\,\frac{(l+1)(k+l+2)(k+2l+3)}6 .
		\]
	\end{theorem}
	
	\begin{proof}
		Let $\Phi_L\subset\Phi$ be the long roots, a subsystem of type $A_2$ with positive roots
		$\alpha_2$, $3\alpha_1+\alpha_2$, $\theta=3\alpha_1+2\alpha_2$, whose coroots are
		$\alpha_2^\vee$, $\alpha_1^\vee+\alpha_2^\vee$, $\alpha_1^\vee+2\alpha_2^\vee$. Let
		$\rho_L^\vee=\alpha_1^\vee+2\alpha_2^\vee$ be half their sum; then
		$\mathrm{diag}(y^2,1,y^{-2})=\rho_L^\vee(y^2)$. Write $t=\exp(2\pi ix_t)$ with
		$x_t=\frac13\vp_1^\vee$ (or its negative), so that $\alpha(t)=1$ for $\alpha\in\Phi_L$ and
		$\mu(t)=\omega^{\pm\langle\mu,\alpha_1^\vee\rangle}$. The group $W_L=W(\Phi_L)$ has index $2$ in
		$W$, and $W=W_L\sqcup(-1)W_L$, with $\varepsilon(-1)=1$. For $u\in W_L$ we have
		$(u\mu)(t)=\mu(t)$. Hence, for $\nu=\lambda+\rho$,
		\[
		A_\nu(g)=\sum_{r\in\{1,-1\}}(r\nu)(t)\sum_{u\in W_L}\varepsilon(u)\,
		y^{2\langle ur\nu,\rho_L^\vee\rangle}
		=\sum_{r\in\{1,-1\}}(r\nu)(t)\prod_{\alpha\in\Phi_L^+}
		\bigl(y^{\langle r\nu,\alpha^\vee\rangle}-y^{-\langle r\nu,\alpha^\vee\rangle}\bigr),
		\]
		by the Weyl denominator formula for $\Phi_L^\vee$. The term $r=-1$ changes the sign of each
		of the three factors, so
		\[
		A_\nu(g)=\bigl(\nu(t)-\nu(t)^{-1}\bigr)\prod_{\alpha\in\Phi_L^+}\bigl(y^{n_\alpha}-y^{-n_\alpha}\bigr),
		\]
		with $n_{\alpha_2}=l+1$, $n_{3\alpha_1+\alpha_2}=k+l+2$, $n_\theta=k+2l+3$. Dividing by the
		same expression for $\nu=\rho$, where these numbers are $1,2,3$, gives the three factors,
		and $\bigl(\nu(t)-\nu(t)^{-1}\bigr)/\bigl(\rho(t)-\rho(t)^{-1}\bigr)
		=\bigl(\omega^{k+1}-\omega^{-(k+1)}\bigr)/\bigl(\omega-\omega^{-1}\bigr)=\varepsilon_k$.
		The equality holds first for generic $y$. The left side is Laurent polynomial
		in $y$, so the product on the right has only removable singularities on
		$\C^\times$. Taking the limit at $y=1$ gives the last assertion.
	\end{proof}
	
	\begin{corollary}\label{cor:G2}
		For $G_2$ and the class $A_2$, $\chi_{k\vp_1+l\vp_2}(t)=0$ if and only if $k\equiv2\pmod3$,
		that is, if and only if $\bar\nu$ does not lie in the orbit $A_1T_1$. Otherwise
		\[
		\chi_{k\vp_1+l\vp_2}(t)=\pm\tfrac13\,D_{A_2}(l+1,\,k+l+2),\qquad D_{A_2}(p,q)=\tfrac12pq(p+q),
		\]
		which is $\pm\frac13$ times the dimension of the irreducible representation of the
		centralizer $\SL_3(\C)$ with highest weight $(l,\,k+l+1)$ in its own labelling.
	\end{corollary}
	
	\begin{proof}
		The first statement is Theorem~\ref{thm:G2product} at $y=1$; $n_{\alpha_1}=k+1$ is divisible
		by $3$ exactly when the short root $\alpha_1$ lies in $B_\nu$, which happens on the orbits
		$G_2$ and $\tilde A_2$. The value $(l+1)(k+l+2)(k+2l+3)/6$ equals $\frac13D_{A_2}(p,q)$ with
		$p=l+1$, $q=k+l+2$, $p+q=k+2l+3$, and $D_{A_2}(p,q)$ is the dimension of the
		$\SL_3$-representation with highest weight $(p-1,q-1)$.
	\end{proof}
	
	\begin{remark}
		In Kostant's formula one specializes along $\rho^\vee$ of the ambient
		group. In Theorem~\ref{thm:G2product} we specialize along $\rho_L^\vee$
		of the centralizer $\SL_3$ and translate by $\omega I$. At $y=1$ we
		recover Theorems~\ref{thm:regimes} and~\ref{thm:formulas}. On the orbit
		$A_1T_1$ the value is $\chi_\lambda(C_3)$ times $g=\frac12x_2(x_1+x_2)$, and the zero set is
		the union of the orbits $G_2$ and $\tilde A_2$. The same argument applies to any element $t$
		of order $3$ and its centralizer $H$, giving
		\[
		\chi_\lambda\bigl(t\rho_H^\vee(y^2)\bigr)=\frac{\sum_{r\in W_H\backslash W}\varepsilon(r)(r\nu)(t)
			\prod_{\alpha\in\Phi_H^+}\bigl(y^{\langle r\nu,\alpha^\vee\rangle}-y^{-\langle r\nu,\alpha^\vee\rangle}\bigr)}
		{\sum_{r\in W_H\backslash W}\varepsilon(r)(r\rho)(t)
			\prod_{\alpha\in\Phi_H^+}\bigl(y^{\langle r\rho,\alpha^\vee\rangle}-y^{-\langle r\rho,\alpha^\vee\rangle}\bigr)},
		\]
		a $y$-analogue of Proposition~\ref{prop:coset}; for $G_2$ it is a single product because
		$|W/W_H|=2$ and $-1\in W\setminus W_H$.
	\end{remark}
	
	\begin{theorem}[Zeros]\label{thm:zeros}
		\leavevmode
		\begin{enumerate}
			\item For $E_6$ and $t$ of type $A_4A_1T_1$, on the orbit $3A_2$,
			$\chi_\lambda(t)=0$ if and only if $n_{P_1}=n_{P_2}=n_{P_3}$ at $w\nu$, that is, the three
			$A_2$ components of $\frac13w\nu$ have the same norm. For example
			$\chi_{\vp_4}(t)=0$, with $\dim V_{\vp_4}=2925$, and
			$\chi_\lambda(t)=0$ for $\lambda=(1,1,1,0,1,1)$, $(1,1,1,3,1,1)$, $(3,2,2,0,2,3)$.
			\item For $E_8$ and $t$ of type $D_7T_1$, on the orbit $E_6A_2$,
			$\chi_\lambda(t)=0$ if and only if $a=b$ for the $A_2$ labels of $w\nu$. For example
			$\chi_\lambda(t)=0$ for $\lambda=\vp_7+2\vp_8$, $\vp_5+\vp_8$, $\vp_3+\vp_6$.
		\end{enumerate}
	\end{theorem}
	
	\begin{proof}
		By~\eqref{eq:reduced} and Theorem~\ref{thm:single}, $\chi_\lambda(t_\cO)\ne0$ on $\cO$, so
		$\chi_\lambda(t)=0$ if and only if $g(w\nu)=0$. In~(1), $n_{P_i}\in\Z$ and $1,\omega$ are
		linearly independent over $\Q$, so $n_{P_1}+\omega n_{P_2}+\omega^2n_{P_3}=0$ if and only if
		the three norms are equal. In~(2), $w\nu$ is dominant for $B_\cO^+$, so $a,b>0$, and
		$c(a,b)=0$ if and only if $a=b$. The examples are exact computations.
	\end{proof}
	
	\begin{proposition}[Factorizing regimes as dimensions]\label{prop:dimform}
		In each of the three cases of complete factorization in
		Proposition~\ref{prop:factor}(1), we can express the nonzero character
		values in terms of irreducible dimensions. Let $\lambda$ be dominant
		with $\bar\nu\in\cO$ and choose $w$ as in Definition~\ref{def:dlambda}.
		\begin{enumerate}
			\item ($G_2$, $A_2$ on $A_1T_1$.) $\chi_\lambda(t)=\pm\frac13\dim V^{\SL_3}$
			(Corollary~\ref{cor:G2}).
			\item ($E_6$, $A_5T_1$ on $D_4T_2$.) Let $z_1,z_2$ be the linear forms of
			Table~\ref{tab:chains}, evaluated at $w\nu$. Then $z_1\equiv z_2\equiv2\pmod 3$, so
			$z_1z_2(z_1+z_2)\ne0$, and
			\[
			\chi_\lambda(t)=\pm\tfrac{27}{4}\;d_\lambda\;D_{A_2}(p,q),
			\]
			where $d_\lambda$ is the $\Spin_8$-dimension of Lemma~\ref{lem:dlambda} and $(p,q)$ is the
			dominant $W(A_2)$-conjugate of $(z_1,z_2)$. Thus $\chi_\lambda(t)$ is $\pm\frac{27}4$ times
			the dimension of the irreducible representation of $\Spin_8\times\SL_3$ with highest
			weight $(\tfrac13w\nu-\rho_{D_4},\,(p-1,q-1))$. In particular $\chi_\lambda(t)\ne0$.
			\item ($E_8$, $D_7T_1$ on $E_6A_2$.) Write $a=3a'$, $b=3b'$ for the $A_2$ labels of
			$w\nu$ and $d_\lambda=d'\cdot D_{A_2}(a',b')$, where $d'$ is the dimension of the
			$E_6$-factor. Let $\eta$ be the weight of $G_2$ described below, with
			the six positive coroot pairings, up to individual signs and permutation,
			given by $a',b',a'+b',a'-b',2a'+b',a'+2b'$. Then
			\[
			\chi_\lambda(t)=\pm54\;d'\;D_{G_2}(\eta).
			\]
			If $a'=b'$ this is $0$. Otherwise, swapping $a'$ and $b'$ if necessary so that $a'>b'$,
			$D_{G_2}(\eta)$ is the dimension of the irreducible representation of $G_2(\C)$ with
			labels $a'-b'-1$ at the short simple root and $b'-1$ at the long simple root, so
			$\chi_\lambda(t)$ is $\pm54$ times the dimension of an irreducible representation of
			$E_6(\C)\times G_2(\C)$.
		\end{enumerate}
	\end{proposition}
	
	\begin{proof}
		(2) By Table~\ref{tab:kappa}, $\kappa_{t_\cO,\cO}=3^3$, and by Table~\ref{tab:formulas},
		$g=\frac18z_1z_2(z_1+z_2)=\frac14D_{A_2}(z_1,z_2)$. Substituting into~\eqref{eq:reduced}
		gives $\pm\frac{27}4d_\lambda D_{A_2}(z_1,z_2)$. The product $z_1z_2(z_1+z_2)$ changes at most
		by a sign under the standard action of $W(A_2)$ on $(z_1,z_2)$, so it equals
		$\pm\,pq(p+q)$. The congruences follow from $\nu_\cO=(1,3,1,1,1,1)$: $z_1$ and $z_2$ are
		sums of two labels of $w\nu$, and $w\nu\equiv\nu_\cO\pmod{3P}$, so both are $\equiv1+1$. Then $z_1+z_2\equiv1$, so no factor vanishes.
		
		(3) Here $\kappa_{t_\cO,\cO}=3^2$ and $g=-\frac1{270}c(a,b)=-\frac1{10}c(a',b')$, so
		\[
		\chi_\lambda(t)=\pm9\,d'\,\tfrac12a'b'(a'+b')\cdot\tfrac1{10}(a'-b')(2a'+b')(a'+2b')
		=\pm\tfrac9{20}\,d'\,\Pi(a',b'),
		\]
		where $\Pi$ is the product of the six linear forms. Now realize $G_2$ on the weight space of
		$A_2$, with the roots of $A_2$ as the long roots (normalized to $(\alpha,\alpha)=2$) and the six
		weights $\pm\varpi_1,\pm\varpi_2,\pm(\varpi_1-\varpi_2)$ of $\C^3\oplus(\C^3)^*$ as the short roots,
		of squared length $\frac23$. The coroot of a short root $s$ is $3s$. For
		$\eta=a'\varpi_1+b'\varpi_2$ the long coroots give $a',b',a'+b'$, and the short ones give
		$3(\eta,\varpi_1)=2a'+b'$, $3(\eta,\varpi_2)=a'+2b'$ and $3(\eta,\varpi_1-\varpi_2)=a'-b'$.
		All six pairings are integers, so $\eta$ lies in the weight lattice of $G_2$. For
		$a'>b'>0$ the simple coroots are those with pairings $a'-b'$ (short root
		$\varpi_1-\varpi_2$) and $b'$ (long root $\gamma_2$). At $\rho_{G_2}$, where both are $1$, the
		six pairings are $1,1,2,3,4,5$, with product $120$. Hence $\Pi=\pm120\,D_{G_2}(\eta)$ and
		$\chi_\lambda(t)=\pm54\,d'\,D_{G_2}(\eta)$. If $a'=b'$, the factor $a'-b'$ vanishes, in
		agreement with Theorem~\ref{thm:zeros}(2). Swapping $a'$ and $b'$ is the reflection in the
		short root $\varpi_1-\varpi_2$, so it changes $\Pi$ only by a sign.
	\end{proof}
	
	For $\lambda=2\vp_8$ we have $d'=1$ and $(a',b')=(1,2)$. After the
	interchange, $\eta=\rho_{G_2}$. Thus $D_{G_2}=1$, and direct evaluation
	gives $\chi_\lambda(t)=54$.

	\begin{remark}
	The relative Weyl group helps explain the extra factors. For $E_6$ with
	$B_\cO=D_4$, the ordered pair $(z_1,z_2)$ has a Weyl orbit of size $270$.
	Precisely six pairs span the original plane. They are obtained by the
	group generated by $(u,v)\mapsto(-u,u+v)$ and $(u,v)\mapsto(u+v,-v)$.
	Thus the pointwise stabilizer has order $51840/270=192=|W(D_4)|$
	and the setwise stabilizer has order $1152$. The quotient acts as
	$W(A_2)$, and $uv(u+v)$ is alternating under its two generators.
		For $E_8$ and $B_\cO=E_6A_2$, the element $-1\in W(E_8)$ composed with the longest element of
		$W(E_6A_2)$ induces the diagram automorphism on both factors. On the $A_2$ labels it acts as
		$(a,b)\mapsto(b,a)$, and together with $W(A_2)$ it generates the dihedral group of order $12$,
		which is $W(G_2)$ in the realization above. Up to a constant, multiplying the $A_2$ dimension polynomial
		by the cubic $c(a,b)$ gives the $G_2$ dimension polynomial. The groups
		$\Spin_8\times\SL_3$ and $E_6\times G_2$ appear here only through their root data. Neither
		is a subgroup of maximal rank of $E_6$, respectively $E_8$, and we do not know a
		representation-theoretic explanation.
	\end{remark}
	
	\begin{theorem}[Non-vanishing]\label{thm:units}
		For each alternating regime $(t,\cO)$ listed in Table~\ref{tab:units}, and every dominant
		$\lambda$ with $\bar\nu\in\cO$,
		\[
		\chi_\lambda(t)\ne0\qquad\text{and}\qquad v_\pi\bigl(h_\lambda(t)\bigr)=
		v_\pi\bigl(h_\lambda(t_\cO)\bigr)+e,
		\]
		with $e=e_{t,\cO}\in\{0,2,4\}$ given in the table. Equivalently, $g_{t,\cO}(w\nu)$ is
		$\pi^e$ times a unit of $\Zp$.
	\end{theorem}
	
	\begin{table}[ht]
		\centering
		\small
		\renewcommand{\arraystretch}{1.1}
		\begin{tabular}{@{}lllccr@{}}
			\toprule
			$G$ & class $t$ & orbit $\cO$ & $d$ & $e$ & points of $\Delta_d$\\
			\midrule
			$G_2$ & $A_2$ & $A_1T_1$ & 2 & 0 & 6\\
			$F_4$ & $B_3T_1$ & $A_2\tilde A_2$ & 3 & 0 & 35\\
			& $C_3T_1$ & $A_2\tilde A_2$ & 3 & 0 & 35\\
			$E_6$ & $D_4T_2$ & $3A_2$ & 3 & 0 & 84\\
			& $A_5T_1$ & $D_4T_2$ & 3 & 0 & 84\\
			& $A_5T_1$ & $A_4A_1T_1$, $A_4A_1T_1'$ & 4 & 2 & $2\times210$\\
			& $A_5T_1$ & $3A_2$ & 6 & 0 & 924\\
			& $D_5T_1$ & $A_5T_1$ & 5 & 2 & 462\\
			& $D_5T_1$ & $D_4T_2$ & 8 & 2 & 3003\\
			& $D_5T_1$ & $A_4A_1T_1$, $A_4A_1T_1'$ & 9 & 0 & $2\times5005$\\
			$E_7$ & $A_6T_1$ & $A_5A_2$ & 3 & 0 & 120\\
			& $D_5A_1T_1$ & $A_5A_2$ & 3 & 0 & 120\\
			& $D_6T_1$ & $A_6T_1$ & 9 & 0 & 11440\\
			& $D_6T_1$ & $A_5A_2$ & 12 & 0 & 50388\\
			& $E_6T_1$ & $A_6T_1$ & 15 & 2 & 170544\\
			& $E_6T_1$ & $D_5A_1T_1$ & 15 & 2 & 170544\\
			& $E_6T_1$ & $A_5A_2$ & 18 & 0 & 480700\\
			$E_8$ & $E_6A_2$ & $A_8$ & 3 & 0 & 165\\
			& $D_7T_1$ & $A_8$ & 6 & 0 & 3003\\
			& $E_7T_1$ & $D_7T_1$ & 21 & 4 & 4292145\\
			& $E_7T_1$ & $A_8$ & 27 & 0 & 23535820\\
			\bottomrule
		\end{tabular}
		\medskip
		\caption{Alternating regimes in which non-vanishing is proved (Theorem~\ref{thm:units}).
			The last column is the size of the determining simplex.}
		\label{tab:units}
	\end{table}
	
	\begin{proof}
		Put $g=g_{t,\cO}$, $b=g(\nu_\cO)$ and $q(\mu)=g(\nu_\cO+3\mu)/b$.
Since $v_\pi(b)=e$ by Section~\ref{sec:computations}, it suffices to
prove that $q(\mu)$ is a unit at $\pi$ for every $\mu\in P$.

		First suppose $B_\cO\ne A_8$. By Lemma~\ref{lem:newton} it suffices
		to check that $(q-1)/\pi$ takes values in $\Zp$ on $\Delta_d$.
		Writing $g=A+\omega B$ with $A,B$ rational polynomials, we checked
		on this simplex that both components are $3^{e/2}$ times $3$-integral
		numbers and that
		\[
		 (A+B)(\nu_\cO+3\mu)\equiv (A+B)(\nu_\cO)\pmod {3^{1+e/2}} .
		\]
		This suffices since $\omega\equiv1\bmod\pi$ and $v_\pi(3)=2$.

		For $A_8$ a change of variables gives a smaller check, including in degree
		$27$. Let $\xi_i$ be the nine sum-zero coordinates of Table~\ref{tab:chains}
		and put $Y_i=3\xi_i$, $u=Y_9$. On $\rho+3P$, the differences $\xi_i-\xi_j$
		are multiples of $3$, so $Y_i\in\Z$ and $Y_i=u+9z_i$ with $z_i\in\Z$.
		Here $u$ is a unit modulo $3$, since its value at $\rho$ is a unit
		and $3\xi_9$ is an integral linear form. We have $\sum z_i=-u$.
		With $S_j=\sum_i z_i^j$, the scaled power sums in the coefficient files are
		\[
		 \sum_i(9\xi_i)^k=3^k\left(9(1-k)u^k+
		 \sum_{j=2}^k\binom kj 9^j u^{k-j}S_j\right).
		\]
		Substitute in each of the three polynomials and collect like terms in
		$u,S_2,\ldots,S_9$. In degrees $3,6,27$ the respective term counts are
		$3,11,1828$. The coefficient of $u^d$ has valuation $v_3=0$ and every
		other coefficient has $v_3\ge1$. Thus all three values are units.
		In all cases~\eqref{eq:reduced} introduces only units, and the matched
		character never vanishes.
	\end{proof}
	
	\begin{observation}\label{obs:remaining}
		Theorems~\ref{thm:zeros} and~\ref{thm:units} leave three cases in which
		the $\pi$-adic valuation of $g_{t,\cO}$ varies on $\cO$.
		For $E_7T_1$ on $E_6A_2$ in $E_8$ ($d=24$), a finer congruence still
		proves nonvanishing (Theorem~\ref{thm:E8nonvan}). For $D_6T_1$ on
		$D_5A_1T_1$ in $E_7$ ($d=9$), the character has zeros
		(Proposition~\ref{prop:zerosE7}). For $D_5T_1$ on $3A_2$ in $E_6$
		($d=11$), the question remains open. We return to the arithmetic of
		these three polynomials in Section~\ref{subsec:closed}.
	\end{observation}
	
	\subsection{Plane sections in higher degree}
In the $18$ cases of degree $d\ge4$, a plane section suffices to
rule out complete splitting. By Lemma~\ref{lem:modp} we can do this
without the explicit formulas of Sections~\ref{subsec:closed}
and~\ref{subsec:allclosed}.
	
	\begin{theorem}\label{thm:nonfactor}
		Let $(t,\cO)$ be one of the alternating regimes of degree $d\ge4$ of Table~\ref{tab:regimes},
		listed in Table~\ref{tab:nonfactor}. Then on each residue coset in $\cO$ the
		polynomial giving $h_\lambda(t)$ does not split completely into linear forms.
		In particular it cannot be a constant multiple of a Weyl dimension polynomial.
		Together with Proposition~\ref{prop:factor}, this leaves exactly three
		complete factorizations among the $28$ alternating regimes.
	\end{theorem}
	
	\begin{proof}
		Let $\nu_0=\nu_\cO$ and write, as in the proof of Theorem~\ref{thm:reduction},
		$G(\eta)=\sum_{w}\varepsilon(w)(w\nu_0)(t)P_t(w\eta)=\prod_{\beta\in B_\cO^+}\langle\eta,\beta^\vee\rangle
		\cdot F(\eta)$. Up to the constant factor $\nu_0(t)$, the coefficients of $G$ lie in $\Z[\omega]$:
		$(w\nu_0-\nu_0)(t)$ is a cube root of unity because $w\nu_0-\nu_0\in Q$, and $P_t(w\eta)$ has
		integer coefficients in the coordinates $\eta_i=\langle\eta,\alpha_i^\vee\rangle$. Each linear form
		$\langle\eta,\beta^\vee\rangle$ has coprime integer coefficients, so their product is primitive and
		Gauss's lemma over the unique factorization domain $\Z[\omega]$ shows that $F$, normalized in
		this way, lies in $\Z[\omega][\eta_1,\dots,\eta_n]$; it is homogeneous of degree $d$. By
		Theorem~\ref{thm:reduction}, on the base coset $h_\lambda(t)$ equals a fixed
		nonzero scalar times the product of the root forms and $F(\nu)$. The dominant
		points there are Zariski dense. On each other coset the Weyl transformation
		in~\eqref{eq:reduced} contributes a linear change of variables and a constant
		phase, since $(w-1)P\subset Q$ and $t^3$ is central.

		Take $p=1073741827$ and reduce $\omega$ to $536887297$ in $\mathbb F_p$.
		We use the scalar multiple $g_{t,\cO}$ of $F$ computed by homogeneous
		interpolation in Section~\ref{sec:computations}. Its rational coefficient
		denominators are prime to $p$. Thus one may clear these denominators
		without affecting the test. For each plane of Table~\ref{tab:nonfactoru}
		substitute $Xu_1+Yu_2+Zu_3$ in the invariant expression. In the two
		marked cases divide the resulting ternary polynomial by the listed
		restricted linear forms, with zero remainder. The remaining forms have
		degrees $4$ and $8$. In these two cases and the other sixteen cases the
		resultant test of Remark~\ref{rem:smoothcheck} gives coprime resultants
		in both charts and a nonzero partial derivative at $(1:0:0)$.
		Lemma~\ref{lem:modp} proves the assertion.
	\end{proof}
	
	\begin{table}[ht]
		\centering
		\small
		\renewcommand{\arraystretch}{1.1}
		\begin{tabular}{@{}lllcl@{}}
			\toprule
			$G$ & class $t$ & orbit $\cO$ & $d$ & smooth factor\\
			\midrule
			$E_6$ & $A_5T_1$ & $A_4A_1T_1$, $A_4A_1T_1'$ & 4 & $F$\\
			& $A_5T_1$ & $3A_2$ & 6 & $F$\\
			& $D_5T_1$ & $A_5T_1$ & 5 & $F/\langle\eta,\alpha_4^\vee\rangle$, degree $4$\\
			& $D_5T_1$ & $D_4T_2$ & 8 & $F$\\
			& $D_5T_1$ & $A_4A_1T_1$, $A_4A_1T_1'$ & 9 & $F$\\
			& $D_5T_1$ & $3A_2$ & 11 & $F$\\
			$E_7$ & $D_6T_1$ & $A_6T_1$ & 9 & $F$\\
			& $D_6T_1$ & $D_5A_1T_1$ & 9 & $F$\\
			& $D_6T_1$ & $A_5A_2$ & 12 & $F$\\
			& $E_6T_1$ & $A_6T_1$ & 15 & $F$ divided by $7$ root forms, degree $8$\\
			& $E_6T_1$ & $D_5A_1T_1$ & 15 & $F$\\
			& $E_6T_1$ & $A_5A_2$ & 18 & $F$\\
			$E_8$ & $D_7T_1$ & $A_8$ & 6 & $F$\\
			& $E_7T_1$ & $D_7T_1$ & 21 & $F$\\
			& $E_7T_1$ & $E_6A_2$ & 24 & $F$\\
			& $E_7T_1$ & $A_8$ & 27 & $F$\\
			\bottomrule
		\end{tabular}
		\medskip
		\caption{The alternating regimes of degree $d\ge4$ (with the two orbits of type $A_4A_1T_1$
			of $E_6$ counted separately, $18$ regimes) and the factor of $\bar F_V$ that defines a smooth
			plane curve in the proof of Theorem~\ref{thm:nonfactor}. For $E_7$, $E_6T_1$ on $A_6T_1$, the
			seven roots are $\alpha_4$, $\alpha_1+\alpha_3$, $\alpha_4+\alpha_5+\alpha_6$,
			$\alpha_1+\alpha_2+\alpha_3+\alpha_4+\alpha_5$, $\alpha_2+\alpha_3+2\alpha_4+\alpha_5+\alpha_6$,
			$\alpha_1+\alpha_2+\alpha_3+\alpha_4+\alpha_5+\alpha_6+\alpha_7$ and
			$\alpha_1+\alpha_2+2\alpha_3+2\alpha_4+2\alpha_5+\alpha_6+\alpha_7$.}
		\label{tab:nonfactor}
	\end{table}
	
	\begin{theorem}[Partial factorization]\label{thm:partial}
		Let $(t,\cO)$ be $E_6$, $D_5T_1$ on $A_5T_1$, or $E_7$, $E_6T_1$ on $A_6T_1$, and let $E$ be the set
		of extra roots of Table~\ref{tab:nonfactor} ($\{\alpha_4\}$, respectively the seven roots listed
		there). Then $B'=B_\cO\cup\pm E$ is a closed subsystem of type $A_5+A_1$, respectively $A_7$, and
		for every dominant $\lambda$ with $\bar\nu\in\cO$
		\[
		h_\lambda(t)=\varepsilon(w)u_t\,c
		 \prod_{\beta\in B'^+}\langle w\nu,\beta^\vee\rangle\cdot H(w\nu),
		\qquad \deg H=4\ \text{or}\ 8,
		\]
		respectively, with $c\in\Q(\omega)^\times$ and $H$ homogeneous and irreducible over $\C$.
	\end{theorem}
	
	\begin{proof}
		Use the invariant expansions of Section~\ref{sec:computations}.
		For each $\beta\in E$ choose the first coefficient of $\beta^\vee$ equal
		to $1$, say at $j$. Substitute
		$\eta_j=-\sum_{i\ne j}(\beta^\vee)_i\eta_i$ in $g_{t,\cO}$.
		The resulting polynomial is zero by exact expansion in each of the eight
		tests. Thus the listed pairwise coprime linear forms divide $g_{t,\cO}$.
		The roots of $B_\cO$ together with $\pm E$ give respectively $32$ and $56$
		roots. Checking the simple roots of the union by their Cartan pairings
		gives $A_5+A_1$ and $A_7$.

		After division the quotient $H$ has degree $4$ or $8$. It is irreducible
		by the smooth plane section just computed. Indeed, a homogeneous
		factorization over $\C$ could be taken over a number field. Make each factor
		primitive over the local ring as in Lemma~\ref{lem:modp}. The reduction
		of the restricted product is nonzero, so both factors would restrict to
		nonzero forms of positive degree, contradicting smoothness by
		Lemma~\ref{lem:factor}. The character identity follows from~\eqref{eq:reduced}
		and the dimension formula.
	\end{proof}
	
	The subsystems $A_5+A_1$ and $A_7$ are the types of the dual centralizers of the principal
	involutions of $E_6$ and $E_7$~\cite{KarE}; we do not know the reason for this. In the
	other $16$ regimes of Table~\ref{tab:nonfactor}, $F$ itself is irreducible over $\C$, by the same
	argument.
	
	\begin{proposition}[Zeros in a regime of degree $9$]\label{prop:zerosE7}
		Let $G=E_7$ and $t$ the class $D_6T_1$, on the orbit $D_5A_1T_1$. Then $\chi_\lambda(t)=0$ for
		the seven weights
		\[
		\begin{gathered}
			(2,1,0,1,0,0,3),\quad(3,0,1,1,0,0,6),\quad(0,2,0,4,1,6,0),\quad(5,3,1,3,1,1,7),\\
			(8,1,10,3,0,2,0),\quad(7,1,3,3,1,1,13),\quad(3,4,8,3,0,8,4),
		\end{gathered}
		\]
		of dimensions $\approx4.9\cdot10^{14}$, $5.6\cdot10^{18}$, $1.4\cdot10^{30}$, $4.6\cdot10^{33}$,
		$1.6\cdot10^{38}$, $5.2\cdot10^{37}$ and $8.2\cdot10^{43}$. The first four are all the zeros with
		$0\le a_i\le7$ (among the $704112$ weights of the orbit in this range). In the coordinates
		of Theorem~\ref{thm:closed}(1), the seven are all the zeros with
		$|X_5|<X_4<\dots<X_1\le105$, $0<y\le105$ and $|z|\le106$
		($19792080$ points of
		$\nu_\cO+3P$). Moreover, if $\chi_\lambda(t)=0$ then $\chi_{c(\lambda+\rho)-\rho}(t)=0$ for every integer
		$c\ge1$ prime to $3$; so there are infinitely many zeros. The fourth and sixth weights above arise in
		this way from the first and second with $c=2$, and the other five are primitive.
	\end{proposition}
	
	\begin{proof}
		In the first box transport each shifted weight to the base coset by
		a Weyl element chosen for its residue. The degree-nine formula of
		Theorem~\ref{thm:closed}(1) vanishes modulo $1000003$ at five points.
		Exact evaluation of the character at these candidates leaves four zeros.

		For the second box enumerate the $X_i$ in $3\Z$, all of the same parity,
		with the stated inequalities, together with $y\in3\Z$ and $z\equiv2\bmod3$.
		Retain precisely the tuples satisfying
		\[
		 -(X_1-X_2)+(X_3-X_4)-X_5+2y-z\equiv4\pmod{12}.
		\]
		Indeed the left side is four times the second ambient label. The map from
		ambient labels to $(\ell_1,\ldots,\ell_5,y,z)$ has determinant $4$ in
		absolute value, and this one integrality condition has index four. The
		residue conditions follow by inversion modulo $3$. Exact substitution
		leaves seven zeros. Applying simple reflections to bring each point to
		the dominant chamber gives the weights displayed above.
		
		For the scaling assertion first transport $\nu$ to $x=w\nu$ on the base
		coset. If $c\equiv1\bmod3$ then $cx$ belongs to this coset. Otherwise
		$-cx$ does, and $-1\in W(E_7)$. Homogeneity and Weyl alternation therefore
		give $N_t(c\nu)=0$ in both cases. The weight $c\nu-\rho$ is dominant.
	\end{proof}
	
	The degree-nine polynomial is irreducible by the smooth section in
	Theorem~\ref{thm:nonfactor}. Thus its hypersurface has no linear component.
	All seven points in the second box have $|X_5|\le6$.
	
	\subsection{Closed formulas in three regimes of higher degree}\label{subsec:closed}
	For the three cases of Observation~\ref{obs:remaining}, we express
	$g_{t,\cO}$ in basic invariants of $W(B_\cO)$. This reduces the number
	of coefficients we need to determine.
	
	\begin{lemma}\label{lem:fit}
		Let $(t,\cO)$ be an alternating regime, $\nu_0=\nu_\cO$, and $F=\nu_0(t)^{-1}G/\prod_{\beta\in B_\cO^+}\langle\eta,\beta^\vee\rangle$
		as in the proof of Theorem~\ref{thm:nonfactor}. Then $F$ is $W(B_\cO)$-invariant. If
		$f_1,\dots,f_n$ are rational homogeneous $W(B_\cO)$-invariant polynomials on $P\otimes\C$ which are
		algebraically independent and whose degrees have product $|W(B_\cO)|$, then
		$F=\sum_mc_mf^m$, summed over the monomials $f^m=\prod f_i^{m_i}$ of weighted degree $d$, with
		unique coefficients $c_m\in\Q(\omega)$, and these are determined by the values of $F$ at any
		set of points at which the matrix $(f^m(\eta_j))$ has full rank.
	\end{lemma}
	
	\begin{proof}
		For $\beta\in B_\cO$, $\langle\nu_0,\beta^\vee\rangle\equiv0\pmod3$, so $s_\beta\nu_0-\nu_0\in3Q$ and the
		phases in $G$ are unchanged by $w\mapsto ws_\beta$; hence $G(s_\beta\eta)=-G(\eta)$. The product
		over $B_\cO^+$ is anti-invariant as well, so $F$ is invariant. Under the hypotheses on the $f_i$,
		$\C[P\otimes\C]^{W(B_\cO)}=\C[f_1,\dots,f_n]$ \cite[Section~3.7]{Hum} (linear forms on the centre
		count as invariants of degree $1$), the monomials $f^m$ are linearly independent, and the rest
		is linear algebra.
	\end{proof}
	
	\begin{theorem}\label{thm:closed}
		In the following three regimes, with $x=w\nu$,
		\[
		 g_{t,\cO}(x)=b_{t,\cO}\,\frac{F(x)}{F(\nu_\cO)}.
		\]
		The respective base ratios are $15,1,90$. The polynomials $F$ are as follows.
		\begin{enumerate}
			\item $E_7$, $D_6T_1$ on $D_5A_1T_1$ ($d=9$). Let $\ell_i=\langle x,\beta_i^\vee\rangle$ for the simple
			roots $\beta_1=\alpha_3+\alpha_4+\alpha_5$, $\beta_2=\alpha_1$, $\beta_3=\alpha_2+\alpha_3+\alpha_4$,
			$\beta_4=\alpha_5+\alpha_6+\alpha_7$, $\beta_5=\alpha_4+\alpha_5+\alpha_6$ of the $D_5$-component of
			$B_\cO$ (with $\beta_3$ the branch node), and put $X_5=\ell_5-\ell_4$, $X_4=\ell_4+\ell_5$,
			$X_3=X_4+2\ell_3$, $X_2=X_3+2\ell_2$, $X_1=X_2+2\ell_1$ (twice the usual orthogonal
			coordinates), $q_k=\sum_iX_i^k$, $e=X_1X_2X_3X_4X_5$, $s=y^2$ with
			$y=\langle x,(\alpha_2+\alpha_4+\alpha_5)^\vee\rangle$ (the $A_1$-component), and $z=x_4+x_7$ (in the
			coordinates $x_i=\langle x,\alpha_i^\vee\rangle$; $z$ is invariant under $W(B_\cO)$). Then
			\begin{multline*}
				F=e\,\bigl(-48q_2^2+384q_2s+864q_2z^2+96q_4-2304s^2-9600sz^2-5520z^4\bigr)+945z^9\\
				-z^7(588q_2+5040s)+z^5(-102q_2^2+336q_2s+564q_4+18144s^2)\\
				+z^3(-36q_2^3+720q_2^2s+168q_2q_4+4032q_2s^2-2400q_4s-192q_6-34560s^3)\\
				+z(q_2^4-112q_2^3s+12q_2^2q_4+1824q_2^2s^2+96q_2q_4s-64q_2q_6-8448q_2s^3\\
				+12q_4^2-2496q_4s^2+256q_6s+48q_8+26880s^4).
			\end{multline*}
			At $\nu_\cO=(3,1,1,1,1,1,1)$ one has $X=(24,18,12,6,0)$, $y=3$, $z=2$ and
			$F(\nu_\cO)=198180864000$.
			\item $E_6$, $D_5T_1$ on $3A_2$ ($d=11$). Let $(a_i,b_i)=(3a_i',3b_i')$ be the labels of the
			component $P_i$ of Table~\ref{tab:chains}, $N_i=a_i'^2+a_i'b_i'+b_i'^2$ and
			$C_i=c(a_i',b_i')=(a_i'-b_i')(2a_i'+b_i')(a_i'+2b_i')$. Then $F=P+\omega P^\tau$, where
			$P^\tau(N_1,N_2,N_3,C_1,C_2,C_3)=P(N_3,N_2,N_1,C_3,C_2,C_1)$ and $P$ is the polynomial of
			Table~\ref{tab:E6P}, with $66$ terms.
			\item $E_8$, $E_7T_1$ on $E_6A_2$ ($d=24$). Take $F=g_{t,\cO}$.
			Its $266$ coefficients are given in \texttt{g831.json}. For the $E_6$
			component use the sums of powers of degrees $2,5,6,8,9,12$ of the forms
			$3(x,\mu)$ on its minuscule orbit of size $27$, with root length squared
			two. The other invariants are $6n(a,b)$ and $3c(a,b)$ for the $A_2$ labels.
			The file specifies every linear form, including the choice of minuscule orbit.
		\end{enumerate}
	\end{theorem}
	
	\begin{proof}
		The listed degrees are the basic degrees of the indicated Weyl groups,
		with a degree-one coordinate on the centre in (1). The power sums on the
		minuscule orbit are invariant by construction. The full-rank matrices of
		Section~\ref{sec:computations} show that the proposed monomials are linearly
		independent. Their counts $33,75,266$ agree with the coefficients of
		$T^d$ in $\prod_i(1-T^{d_i})^{-1}$ for the basic degrees $d_i$, so these
		monomials span the homogeneous invariant spaces. Exact solution gives
		the expressions above. For (2) the table gives $P(\nu_\cO)=44800$ and
		$P^\tau(\nu_\cO)=0$. The coefficient comparison uses
		$\sum_j(3x_j^{(i)})^2=54N_i$ and $\sum_j(3x_j^{(i)})^3=81C_i$.
	\end{proof}
	
	\begin{table}[ht]
		\centering
		\small
		\renewcommand{\arraystretch}{1.2}
		\begin{tabular}{@{}ll@{}}
			\toprule
			monomial & coefficient in $P$\\
			\midrule
			$C_1^3$ & $4N_1-4N_2-9N_3$\\
			$C_1^2C_2$ & $-3(4N_1-4N_2-3N_3)$\\
			$C_1^2C_3$ & $3(N_1+8N_2-6N_3)$\\
			$C_1C_2^2$ & $3(4N_1-4N_2+3N_3)$\\
			$C_1C_2C_3$ & $-33(N_1-N_2)$\\
			$C_1C_3^2$ & $-3(2N_1-11N_2+3N_3)$\\
			$C_2^3$ & $-4N_1+4N_2-9N_3$\\
			$C_2^2C_3$ & $-3(8N_1+N_2-6N_3)$\\
			$C_2C_3^2$ & $3(11N_1-2N_2-3N_3)$\\
			$C_3^3$ & $-5(N_1-N_2)$\\
			$C_1$ & $-27(N_1-N_2)\bigl(N_1^3-3N_1^2N_2-4N_1^2N_3+3N_1N_2^2+6N_1N_2N_3+5N_1N_3^2$\\
			& \hfill$-N_2^3+2N_2^2N_3-7N_2N_3^2-2N_3^3\bigr)$\\
			$C_2$ & $-27(N_1-N_2)\bigl(N_1^3-3N_1^2N_2-2N_1^2N_3+3N_1N_2^2-6N_1N_2N_3+7N_1N_3^2$\\
			& \hfill$-N_2^3+4N_2^2N_3-5N_2N_3^2+2N_3^3\bigr)$\\
			$C_3$ & $27(N_1-N_2)\bigl(N_1^3-3N_1^2N_2-2N_1^2N_3-3N_1N_2^2+6N_1N_2N_3+N_1N_3^2$\\
			& \hfill$+N_2^3-2N_2^2N_3+N_2N_3^2\bigr)$\\
			\bottomrule
		\end{tabular}
		\medskip
		\caption{The polynomial $P$ of Theorem~\ref{thm:closed}(2), $E_6$, $D_5T_1$ on $3A_2$:
			$P=\sum(\text{monomial})\cdot(\text{coefficient})$. Every term contains some $C_i$.}
		\label{tab:E6P}
	\end{table}
	
	\begin{theorem}[Non-vanishing for $E_8$, $E_7T_1$ on $E_6A_2$]\label{thm:E8nonvan}
		Let $G=E_8$, $t$ the class $E_7T_1$ and $\lambda$ dominant with $\bar\nu$ in the orbit of type
		$E_6A_2$. Write $a=3a'$, $b=3b'$ for the labels of the $A_2$-component of $w\nu$ (with
		$\gamma_1,\gamma_2$ as in Table~\ref{tab:chains}). Then $\chi_\lambda(t)\ne0$, and
		\[
		v_\pi\bigl(g_{t,\cO}(w\nu)\bigr)=\begin{cases}
		4,&a'-b'\not\equiv1\pmod3,\\
		6,&a'-b'\equiv1\pmod3.
		\end{cases}
		\]
	\end{theorem}
	
	\begin{proof}
	Write $z=a'-b'$ and $x=\nu_\cO+3\mu$. We prove the stronger congruence
	\[
	 g_{t,\cO}(x)\equiv 9(2+7z^3-3z^6)\pmod{81\Z_{(3)}} .
	\]
	Both sides are polynomials in the ambient fundamental-weight coordinates of
	$\mu$ of total degree at most $24$. The congruence holds by exact evaluation
	on the $10518300$ points of $\Delta_{24}$ using the coefficients in
	\texttt{g831.json}. For clarity, every linear form in that file is divisible
	by $3$ on this coset. Divide each form by $3$ and absorb $3^{24}$ into the
	coefficients. Their minimum $3$-adic valuation is then $-16$.
	Multiplying both sides by $3^{16}$ permits the entire check modulo $3^{20}$,
	using only denominators prime to three. The calculation is described in
	Section~\ref{sec:computations}. Apply Lemma~\ref{lem:newton} to the difference
	divided by $81$ and use $\Zp\cap\Q=\Z_{(3)}$.

	Since $(z+3)^3\equiv z^3\bmod9$, the right side modulo $81$ is $18,54,9$
	for $z\equiv0,1,2\bmod3$, respectively. These residues have $3$-adic
	valuations $2,3,2$. Multiplication by two converts them to $v_\pi$.
	The matched value is nonzero by Theorem~\ref{thm:single}.
	\end{proof}
	
The only vanishing question still open concerns the class $D_5T_1$
on the orbit $3A_2$ in $E_6$. Here the polynomial of degree $11$ has
a $3$-adic zero in the closure of the base coset. This explains why
no congruence modulo a fixed power of $\pi$ settles the question.
	
	\begin{proposition}[The open regime]\label{prop:E6open}
		Let $G=E_6$, $t$ the class $D_5T_1$, on the orbit $3A_2$, with the notation of
		Theorem~\ref{thm:closed}(2).
		\begin{enumerate}
			\item $\chi_\lambda(t)=0$ if and only if $P=P^\tau=0$ at $w\nu$.
			\item $P$ vanishes identically on $\{N_1=N_2,\ C_1=-C_2\}$ (that is, $P_2$ is dual to $P_1$), and
			$P^\tau$ on $\{N_2=N_3,\ C_2=-C_3\}$. Points of $\nu_\cO+3P$ of the second kind exist, and at them
			$\chi_\lambda(t)=0$ if and only if $P=0$. Every term of $P$ contains some $C_i$, so $F$
			vanishes where all three components are self-dual, but no point of $\nu_\cO+3P$ has this
			property.
			\item $F$ has a zero in the $3$-adic closure of $\nu_\cO+3P$. Hence $v_\pi(\chi_\lambda(t))$ is
			unbounded on $\cO$. In particular no fixed power of $\pi$ can certify
			nonvanishing by excluding zero modulo that power.
			\item The polynomial $F$ has a real zero and a zero in the closure of the
			coset in $\Z_\ell^6$ for every prime $\ell$.
		\end{enumerate}
	\end{proposition}
	
	\begin{proof}
		Part (1) follows from the independence of $1,\omega$ over $\Q$.
		For (2) substitute in Table~\ref{tab:E6P}. In the order of
		Table~\ref{tab:chains}, put $(a,b,c,d,e,f)=(a'_1,b'_1,a'_2,b'_2,a'_3,b'_3)$.
		The matrix of the unscaled labels has determinant $3$ in absolute value.
		Inverting it shows that the base coset is specified by
		\[
		 -a+b+c-d-e+f\equiv1\pmod3 .
		\]
		In particular, three self-dual components are impossible there.

		For (3) consider $x(t)=(4,1,-8,7,-8,4)+t(3,0,-3,6,-3,3)$.
		The three pairs of scaled labels are $(-3,2t),(t,2t+1),(2t+1,t)$.
		Thus $P^\tau=0$ along the whole line. Substitution gives
		\[
		 P=16(3t+4)(6t-1)J(t),
		\]
		\[
		\begin{aligned}
		 J(t)={}&17496t^8+30618t^7-164025t^6-332100t^5+505386t^4\\
		 &+304668t^3-489285t^2+113834t-9032 .
		\end{aligned}
		\]
		Since $J(1)=-22440$ and $J'(1)=-219544$, Hensel's lemma gives a zero
		in $1+3\Z_3$. Approximate the resulting point modulo arbitrarily high
		powers of three by strictly positive ambient labels in $\rho+3P$.
		The fixed denominator in the character formula has bounded valuation and
		the root product is integral, proving the unboundedness claim.

	For (4) the closure for $\ell\ne3$ is the entire lattice $\Z_\ell^6$,
		which contains the origin. The real assertion follows already from
		homogeneity. We give a regular real zero below.
	\end{proof}
	
	Although no fixed power of $3$ suffices to exclude a zero, the two
	equations $P=P^\tau=0$ impose congruences on the three norms.
	Reversing the second pair of labels makes the symmetry of these
	equations more apparent. Write
	\[
	 (r_1,s_1)=(a'_1,b'_1),\qquad (r_2,s_2)=(b'_2,a'_2),\qquad
	 (r_3,s_3)=(a'_3,b'_3).
	\]
	Put $N(r,s)=r^2+rs+s^2$, $C(r,s)=(r-s)(2r+s)(r+2s)$ and
	$D(r,s)=rs(r+s)$. Denote the three values of $N$ by $x,y,z$ and
	those of $C$ by $u,v,w$, in that order. Thus $(x,y,z)=(N_1,N_2,N_3)$
	and $(u,v,w)=(C_1,-C_2,C_3)$ in the original notation. Since
	$C(r,s)\equiv s-r\pmod3$, the base coset is given by
	$S=u+v+w\equiv1\pmod3$. Set
	\[
	 H=P(x,y,z,u,-v,w),\qquad K=P(z,y,x,w,-v,u).
	\]
	By Table~\ref{tab:E6P}, the transpositions $(12)$ and $(13)$ of the
	pairs send $(H,K)$ to $(-H,K-H)$ and $(K,H)$, respectively. Since
	these transpositions generate the symmetric group, we may permute
	the pairs freely when solving $H=K=0$.

	\begin{proposition}[A necessary condition for vanishing]\label{prop:E6necessary}
	Suppose $H=K=0$ on the base coset. After permuting the pairs we have
	$u\equiv v\equiv1$ and $w\equiv-1\pmod3$. In particular, none of
	the three $A_2$ components is self-dual. Moreover,
	\[
	 x\equiv y\pmod{2187},\qquad v_3(x-z)=v_3(y-z)=2.
	\]
	More precisely, $v_3(x-y)=2+v_3(u-v)$, where $v_3(0)=+\infty$.
	\end{proposition}

	\begin{proof}
	From Table~\ref{tab:E6P} we obtain $H\equiv(x-y)S^3\pmod3$.
	To determine the remainder on division by $x-y$, we set $x=y$
	in the same table. We obtain
	\begin{equation}\label{eq:E6split}
	 H=(x-y)Q-9(u-v)S(zS-3wy),\qquad Q\equiv S^3\pmod3,
	\end{equation}
	where $Q$ has integral coefficients. Reducing $H=K=0$ modulo $3$
	and using $S\equiv1\pmod3$ gives $x\equiv y\equiv z\pmod3$.
	Since $N\equiv C^2\pmod3$, either all of $u,v,w$ are divisible by
	$3$ or none is. The first possibility contradicts $S\equiv1\pmod3$.
	Of the three residues, two must therefore be $1$ and the third $-1$.
	In particular, no pair has equal labels.

	Both $Q$ and $zS-3wy$ are units at $3$. Hence~\eqref{eq:E6split}
	gives $v_3(x-y)=2+v_3(u-v)$. Applying the same identity to the
	pairs with opposite signs gives $v_3(x-z)=v_3(y-z)=2$.

	For the two pairs with the same sign, we use the identity
	\begin{equation}\label{eq:E6disc}
	 4N^3-C^2=27D^2,\qquad 3\mid D\quad\text{if }3\nmid N .
	\end{equation}
	Indeed, if $r\not\equiv s\pmod3$, then one of $r,s,r+s$ is divisible
	by $3$. If $u=v$, equation~\eqref{eq:E6split} gives $x=y$.
	Otherwise put $h=v_3(u-v)$. Subtracting~\eqref{eq:E6disc} for the
	first two pairs and using the fact that $u+v$ is a unit, we find
	\[
	 h=v_3(u^2-v^2)\ge\min\{v_3(x-y),5\}=\min\{h+2,5\}.
	\]
	Thus $h\ge5$ and $3^7\mid x-y$.
	\end{proof}

	\begin{corollary}[Nonvanishing for scaled labels at most $600$]\label{cor:E6box}
	For $D_5T_1$ on $3A_2$ in $E_6$, the character is nonzero whenever
	the transported shifted weight on the base coset satisfies
	$1\le a'_i,b'_i\le600$ for $i=1,2,3$.
	\end{corollary}
	\begin{proof}
	By Proposition~\ref{prop:E6open}(1), it suffices to exclude common
	zeros of $H$ and $K$. Among the tuples satisfying the necessary
	conditions of Proposition~\ref{prop:E6necessary}, the congruences
	$H\equiv K\equiv0\pmod{1009}$ leave $41\,900$ candidates up to
	permutation. At each candidate at least one of $H,K$ is nonzero
	over $\Z$. We give the details in Section~\ref{sec:E6search}.
	\end{proof}
	\begin{proposition}[Zeros off the coset]\label{prop:E6off}
		In the setting of Proposition~\ref{prop:E6open}, regard $F$ as a polynomial on all of $P$.
		\begin{enumerate}
			\item $F$ has many integer zeros: for instance $22869$ of the $177147$ points of $P$ with
			labels $1\le a_i,b_i\le9$. Every one of them is non-regular, that is, lies on a root hyperplane.
			\item For $\alpha=\alpha_4,\alpha_5,\alpha_6$ (roots not in $B_\cO$), both $P$ and $P^\tau$ restricted to
			$\{\langle\eta,\alpha^\vee\rangle=0\}$ are products of eight linear forms and an irreducible cubic; for
			$\alpha=\alpha_6$ the eight linear forms are restrictions of root forms.
			\item There is no zero at the $152347794$ regular points of $P$ with labels $1\le a_i,b_i\le30$.
			\item $F$ has real zeros off all root hyperplanes.
		\end{enumerate}
	\end{proposition}
	
	\begin{proof}
		For (1) and (3) use the unscaled pairs $(a_i,b_i)$. The congruence in the
		preceding proof now has right side zero. By homogeneity the factor $3^{-11}$
		may be omitted. We enumerated these tuples using exact integer arithmetic,
		testing regularity against all $36$ positive roots. For (2), set the indicated
		ambient label equal to zero and factor over $\Q$. Each of the six
		factorizations has degree list $1^8,3$ with multiplicities one. For $\alpha_6$
		the linear factors agree up to scaling with restricted root forms.

		For (4) the polynomial in the preceding proof satisfies
		$J(2)=-3941704$ and $J(3)=26569504$. For each positive root $\alpha$ direct
		substitution gives
		$\langle x(2),\alpha^\vee\rangle\langle x(3),\alpha^\vee\rangle>0$.
		No root hyperplane therefore meets the segment. A root of $J$ in $(2,3)$
		gives the required regular real zero.
	\end{proof}
	
	\begin{remark}\label{rem:E6heur}
		Every integral zero we found lies on a root hyperplane. Over $\mathbb R$,
		however, the preceding example gives a zero away from all root
		hyperplanes. There is also a solution on the base coset modulo $3^k$
		for every $k$, by Proposition~\ref{prop:E6open}(3). Neither calculation
		settles the existence of a regular integral zero.
	\end{remark}
	
\subsection{The remaining fifteen character ratios}\label{subsec:allclosed}
Theorem~\ref{thm:formulas} accounts for the ten ratios of degree at most
three and Theorem~\ref{thm:closed} for three of higher degree.
We compute the other fifteen by Lemma~\ref{lem:fit}.
	
	\begin{theorem}\label{thm:allclosed}
		For each of the remaining $15$ alternating regimes of degree $d\ge4$ (Table~\ref{tab:allclosed}),
		$g_{t,\cO}(x)=b_{t,\cO}F(x)/F(\nu_\cO)$, where $F$ is homogeneous in the
		basic invariants listed there. The accompanying files give the coefficients
		of $g_{t,\cO}$ itself. Four examples follow.
		\begin{enumerate}
			\item $E_8$, $D_7T_1$ on $A_8$ ($d=6$): with $x_1,\dots,x_9$ the $A_8$-coordinates of
			Table~\ref{tab:chains} and $p_m=\sum_jx_j^m$,
			\[
			F=5p_2^3-42p_2p_4-8p_3^2+72p_6 .
			\]
			\item $E_6$, $D_5T_1$ on $A_5T_1$ ($d=5$): with $A_5$-coordinates $x_1,\dots,x_6$ for the chain
			$\alpha_2+\alpha_4+\alpha_5$, $\alpha_6$, $\alpha_3+\alpha_4+\alpha_5$, $\alpha_1$, $\alpha_2+\alpha_3+\alpha_4$, $p_m=\sum_j(6x_j)^m$
			and $z=\langle x,\alpha_4^\vee\rangle$,
			\[
			F=z\,\bigl(4p_4-p_2^2-108p_2z^2+6804z^4\bigr).
			\]
			The factor $z$ is the extra root of Theorem~\ref{thm:partial}, and the quartic is the
			irreducible factor $H$.
			\item $E_6$, $A_5T_1$ on $3A_2$ ($d=6$): let $u_i=\sum_j(3x^{(i)}_j)^2$ and $v_i=\sum_j(3x^{(i)}_j)^3$
			for the $A_2$-coordinates of the components with chains $(\alpha_4+\alpha_5+\alpha_6,\ \alpha_2+\alpha_3+\alpha_4)$,
			$(\alpha_3+\alpha_4+\alpha_5,\ \alpha_1+\dots+\alpha_6)$, $(\alpha_2+\alpha_4+\alpha_5,\ \alpha_1+\alpha_3+\alpha_4)$. Then
			\[
			F=\sum_iu_i^3-3\sum_{i\ne j}u_i^2u_j+15u_1u_2u_3+8\bigl(v_1^2+v_2^2+v_3^2-v_1v_2+v_1v_3+v_2v_3\bigr).
			\]
			\item $E_6$, $A_5T_1$ on $A_4A_1T_1$ ($d=4$): with $A_4$-coordinates for the chain
			$\alpha_2+\alpha_4+\alpha_5$, $\alpha_1+\alpha_3$, $\alpha_4+\alpha_5+\alpha_6$, $\alpha_2+\alpha_3+\alpha_4$, $p_m=\sum_j(5x_j)^m$,
			$s=2\langle x,(\alpha_3+\alpha_4+\alpha_5)^\vee\rangle^2$ and
			$z=-2n_1-n_3-3n_4+n_5+2n_6$, with $n_i=\langle x,\alpha_i^\vee\rangle$,
			\[
			F=1875s^2-100sp_2-500sz^2+4p_2^2-8p_2z^2+32p_3z-8p_4+60z^4 .
			\]
			For the orbit $A_4A_1T_1'$ use the same expression after applying the
			diagram automorphism to the ambient labels.
		\end{enumerate}
		In this table all $F$ can be taken rational except for $E_6$, $D_5T_1$
		on $D_4T_2$, $A_4A_1T_1$ and $A_4A_1T_1'$.
	\end{theorem}
	
	\begin{proof}
		Take the power sums on $A$ components, even power sums and the coordinate
		product on $D$ components, and independent linear forms on the fixed space.
		These generate the invariant ring. Homogeneous interpolation as in
		Theorem~\ref{thm:closed} determines the coefficients uniquely.
		Section~\ref{sec:computations} specifies the matrices and base ratios.
		The three exceptional rows follow by comparing the two rational coefficient
		vectors in the basis $1,\omega$.
	\end{proof}
	
	\begin{table}[ht]
		\centering
		\small
		\renewcommand{\arraystretch}{1.1}
		\begin{tabular}{@{}lllclrr@{}}
			\toprule
			$G$ & class $t$ & orbit $\cO$ & $d$ & invariants of $W(B_\cO)$ & monomials & terms\\
			\midrule
			$E_6$ & $A_5T_1$ & $A_4A_1T_1$, $A_4A_1T_1'$ & 4 & $A_4$: $2,3,4,5$; $A_1$: $2$; $z$ & 8 & 8\\
			& $A_5T_1$ & $3A_2$ & 6 & $3\times A_2$: $2,3$ & 16 & 16\\
			& $D_5T_1$ & $A_5T_1$ & 5 & $A_5$: $2,\dots,6$; $z$ & 7 & 4\\
			& $D_5T_1$ & $D_4T_2$ & 8 & $D_4$: $2,4,6,4$; $z_1,z_2$ & 50 & 38 / 22\\
			& $D_5T_1$ & $A_4A_1T_1$, $A_4A_1T_1'$ & 9 & $A_4$: $2,3,4,5$; $A_1$: $2$; $z$ & 47 & 38 / 45, 38 / 40\\
			$E_7$ & $D_6T_1$ & $A_6T_1$ & 9 & $A_6$: $2,\dots,7$; $z$ & 28 & 25\\
			& $D_6T_1$ & $A_5A_2$ & 12 & $A_5$: $2,\dots,6$; $A_2$: $2,3$ & 59 & 59\\
			& $E_6T_1$ & $A_6T_1$ & 15 & $A_6$: $2,\dots,7$; $z$ & 131 & 120\\
			& $E_6T_1$ & $D_5A_1T_1$ & 15 & $D_5$: $2,4,6,8,5$; $A_1$: $2$; $z$ & 161 & 161\\
			& $E_6T_1$ & $A_5A_2$ & 18 & $A_5$: $2,\dots,6$; $A_2$: $2,3$ & 231 & 155\\
			$E_8$ & $D_7T_1$ & $A_8$ & 6 & $A_8$: $2,\dots,9$ & 4 & 4\\
			& $E_7T_1$ & $D_7T_1$ & 21 & $D_7$: $2,4,\dots,12,7$; $z$ & 177 & 168\\
			& $E_7T_1$ & $A_8$ & 27 & $A_8$: $2,\dots,9$ & 296 & 281\\
			\bottomrule
		\end{tabular}
		\medskip
		\caption{The remaining $15$ regimes. The last columns count invariant
		monomials and nonzero terms of $g_{t,\cO}$ in the supplied coordinates.
		For independent rational parts $A,B$ of $g=A+\omega B$ the counts are
		given as $A/B$. These counts depend on the choice of generators.}
		\label{tab:allclosed}
	\end{table}
	
	\section{Worked examples}\label{sec:worked}

	\subsection{The two classes in \texorpdfstring{$G_2$}{G2}}
	Here $\alpha_1$ is short, $\theta=3\alpha_1+2\alpha_2$, and the positive roots are
	$\alpha_1,\alpha_1+\alpha_2,2\alpha_1+\alpha_2$ (short) and
	$\alpha_2,3\alpha_1+\alpha_2,3\alpha_1+2\alpha_2$ (long).
	The Kac coordinates $(1;0,1)$ and $(0;1,0)$ give the two classes
	of order $3$: $C_3=\exp(2\pi i\vp_2^\vee/3)$, with $\Phi_{C_3}=\{\pm(2\alpha_1+\alpha_2)\}$ of type
	$\tilde A_1$ and $6$ cosets, and $t_{A_2}=\exp(2\pi i\vp_1^\vee/3)$, with $\Phi_{t}$ the long roots,
	of type $A_2$, and $2$ cosets. The group $P/3P$ has $9$ elements and splits into three
	$W$-orbits: $\{0\}$ (with $B_\nu=\Phi$), an orbit of size $2$ with $B_\nu$ the short roots
	($\tilde A_2$), and an orbit of size $6$ with $B_\nu$ a single long root ($A_1T_1$). For
	$\nu=(k+1,l+1)$ the orbit is decided by $k\bmod3$ and $l\bmod 3$: $B_\nu$ contains a short root
	exactly when $3\mid n_{\alpha_1}=k+1$, and then $\bar\nu$ lies in $\{0\}$ or in the orbit
	$\tilde A_2$. Theorem~\ref{thm:regimes} predicts (Table~\ref{tab:regimes}): both classes vanish
	for $k\equiv2\pmod 3$; on the orbit $A_1T_1$ the value at $C_3$ is the single term
	$\pm d_\lambda=\pm\frac13n_\beta$, where $\beta$ is the long root in $B_\nu$, and the value at
	$t_{A_2}$ is alternating of degree $2$, given by Theorem~\ref{thm:G2product}.
	Table~\ref{tab:G2small} lists the exact values for $0\le k,l\le3$.
	
	\begin{table}[ht]
		\centering
		\small
		\renewcommand{\arraystretch}{1.08}
		\begin{tabular}{@{}crlcrrr@{}}
			\toprule
			$(k,l)$ & $\dim V_\lambda$ & $B_\nu$ & $\beta$ & $\pm\frac13n_\beta$ & $\chi_\lambda(C_3)$ & $\chi_\lambda(t_{A_2})$\\
			\midrule
			$(0,0)$ & 1 & $A_1T_1$ & $3\alpha_1+2\alpha_2$ & 1 & 1 & 1\\
			$(0,1)$ & 14 & $A_1T_1$ & $3\alpha_1+\alpha_2$ & 1 & $-1$ & 5\\
			$(0,2)$ & 77 & $A_1T_1$ & $\alpha_2$ & 1 & $-1$ & 14\\
			$(0,3)$ & 273 & $A_1T_1$ & $3\alpha_1+2\alpha_2$ & 3 & 3 & 30\\
			$(1,0)$ & 7 & $A_1T_1$ & $3\alpha_1+\alpha_2$ & 1 & 1 & $-2$\\
			$(1,1)$ & 64 & $A_1T_1$ & $3\alpha_1+2\alpha_2$ & 2 & $-2$ & $-8$\\
			$(1,2)$ & 286 & $A_1T_1$ & $\alpha_2$ & 1 & 1 & $-20$\\
			$(1,3)$ & 896 & $A_1T_1$ & $3\alpha_1+\alpha_2$ & 2 & 2 & $-40$\\
			$(2,0)$ & 27 & $\tilde A_2$ & --- & --- & 0 & 0\\
			$(2,1)$ & 189 & $\tilde A_2$ & --- & --- & 0 & 0\\
			$(2,2)$ & 729 & $G_2$ & --- & --- & 0 & 0\\
			$(2,3)$ & 2079 & $\tilde A_2$ & --- & --- & 0 & 0\\
			$(3,0)$ & 77 & $A_1T_1$ & $3\alpha_1+2\alpha_2$ & 2 & 2 & 5\\
			$(3,1)$ & 448 & $A_1T_1$ & $3\alpha_1+\alpha_2$ & 2 & $-2$ & 16\\
			$(3,2)$ & 1547 & $A_1T_1$ & $\alpha_2$ & 1 & $-1$ & 35\\
			$(3,3)$ & 4096 & $A_1T_1$ & $3\alpha_1+2\alpha_2$ & 4 & 4 & 64\\
			\bottomrule
		\end{tabular}
		\medskip
		\caption{$G_2$: values at the two classes of order $3$ for $\lambda=k\vp_1+l\vp_2$,
			$0\le k,l\le 3$, computed with Proposition~\ref{prop:coset}. The column $\beta$ gives the
			long root in $B_\nu$ and the next column $\frac13n_\beta=\frac13\langle\nu,\beta^\vee\rangle$, so that
			$\chi_\lambda(C_3)=\pm\frac13n_\beta$ (Theorem~\ref{thm:principal}); the last column agrees with
			$\varepsilon_k(l+1)(k+l+2)(k+2l+3)/6$ (Theorem~\ref{thm:G2product}).}
		\label{tab:G2small}
	\end{table}
	
	For instance, for $\lambda=\vp_2$ (the adjoint representation) we have $\nu=(1,2)$,
	$n_{3\alpha_1+\alpha_2}=3$, so $B_\nu=\{\pm(3\alpha_1+\alpha_2)\}$ and $d_\lambda=1$; the two coset
	representatives of $W_{t_{A_2}}\backslash W$ are $1$ and $-1$, and the proof of
	Theorem~\ref{thm:G2product} gives $\chi_{\vp_2}(t_{A_2})=\varepsilon_0\cdot(1+1)(0+1+2)(0+2+3)/6=5$,
	which is $\dim\mathfrak{sl}_3-\frac12\dim\mathfrak p=8-3$.
	
	\subsection{The principal element of \texorpdfstring{$E_8$}{E8}}
	Let $G=E_8$, so $C_3=\exp(2\pi i\rho^\vee/3)$ has centralizer of type $A_8$, and $B_\rho=\Phi_{C_3}$
	has $36$ positive roots of height divisible by $3$. We use the simple roots
	$\gamma_1,\dots,\gamma_8$ of $B_\rho$ listed in Table~\ref{tab:chains} (they form an $A_8$ chain:
	consecutive ones pair to $-1$). Take $\lambda=\vp_4$, of dimension $6899079264$. One finds
	$w\in W$ with $w\nu\equiv\rho\pmod{3P}$, $w\nu$ dominant for $B_\rho^+$ and $\varepsilon(w)=1$, and
	\[
	\bigl(\langle w\nu,\gamma_j^\vee\rangle\bigr)_{j=1}^8=(6,3,3,3,6,3,3,6).
	\]
	Hence $\frac13w\nu-\rho_{A_8}$ has labels $(1,0,0,0,1,0,0,1)$, which is the highest weight of an
	irreducible representation of $\SL_9(\C)$ of dimension $d_\lambda=8316$, and
	Theorem~\ref{thm:principal}(2) gives $\chi_{\vp_4}(C_3)=d_\lambda/d_0=8316/9=924$, in agreement with
	Table~\ref{tab:fundE8}. Table~\ref{tab:E8principal} lists the same data for all fundamental
	weights.
	
	\begin{table}[ht]
		\centering
		\small
		\renewcommand{\arraystretch}{1.1}
		\begin{tabular}{@{}crcllrr@{}}
			\toprule
			$i$ & $\dim V_{\vp_i}$ & $\varepsilon(w)$ & $\langle w\nu,\gamma_j^\vee\rangle$ & $\SL_9$ weight & $d_\lambda$ &
			$\chi_{\vp_i}(C_3)$\\
			\midrule
			1 & 3\,875 & $+$ & $(9,3,3,3,3,3,3,3)$ & $(2,0,0,0,0,0,0,0)$ & 45 & 5\\
			2 & 147\,250 & $-$ & $(6,3,3,3,3,3,6,3)$ & $(1,0,0,0,0,0,1,0)$ & 315 & $-35$\\
			3 & 6\,696\,000 & & \multicolumn{3}{l}{$\bar\nu\notin W\rho+3P$} & 0\\
			4 & 6\,899\,079\,264 & $+$ & $(6,3,3,3,6,3,3,6)$ & $(1,0,0,0,1,0,0,1)$ & 8\,316 & 924\\
			5 & 146\,325\,270 & $-$ & $(6,6,3,3,3,3,3,6)$ & $(1,1,0,0,0,0,0,1)$ & 2\,079 & $-231$\\
			6 & 2\,450\,240 & $+$ & $(6,3,3,3,3,3,3,9)$ & $(1,0,0,0,0,0,0,2)$ & 396 & 44\\
			7 & 30\,380 & $+$ & $(3,3,3,3,6,3,3,3)$ & $(0,0,0,0,1,0,0,0)$ & 126 & 14\\
			8 & 248 & $-$ & $(3,6,3,3,3,3,3,3)$ & $(0,1,0,0,0,0,0,0)$ & 36 & $-4$\\
			\bottomrule
		\end{tabular}
		\medskip
		\caption{$E_8$, principal element $C_3$: the transported weight $w\nu$ in the coordinates of the
			$A_8$ chain of Table~\ref{tab:chains}, the $\SL_9$ highest weight $\frac13w\nu-\rho_{A_8}$, its
			dimension $d_\lambda$, and $\chi_{\vp_i}(C_3)=\varepsilon(w)d_\lambda/9$.}
		\label{tab:E8principal}
	\end{table}
	
	\subsection{An alternating regime of degree \texorpdfstring{$3$}{3}}
	Keep $G=E_8$ and take the class $t=t_{E_6A_2}$ on the orbit $A_8$ of $\rho$, an alternating regime
	of degree $3$ with $g_{t,\cO}=-\frac3{3080}p_3(A_8)$ (Theorem~\ref{thm:formulas}). For
	$\lambda=\vp_1$ the labels $(9,3,3,3,3,3,3,3)$ of Table~\ref{tab:E8principal} give, with
	$\sum x_j=0$ and $x_j-x_{j+1}=\langle w\nu,\gamma_j^\vee\rangle$,
	\[
	x=\tfrac13(52,\,25,\,16,\,7,\,-2,\,-11,\,-20,\,-29,\,-38),\qquad p_3(x)=\tfrac{8008}3,\qquad
	g_{t,\cO}(w\nu)=-\tfrac{13}5,
	\]
	so~\eqref{eq:reduced} gives $\chi_{\vp_1}(t)=\chi_{\vp_1}(C_3)\cdot(-\frac{13}5)=5\cdot(-\frac{13}5)=-13$,
	as in Table~\ref{tab:fundE8}. In the same way the labels of Table~\ref{tab:E8principal} give
	$g=\frac8{35},\,\frac{137}{308},\,-\frac{130}{77},\,\frac{71}{44},\,\frac5{14},\,-\frac54$ for
	$i=2,4,5,6,7,8$, and hence the values $-8,411,390,71,5,5$ in the column $E_6A_2$ of
Table~\ref{tab:fundE8}. Although $g$ takes nonintegral values,
the product $\chi_\lambda(C_3)\,g(w\nu)$ is integral.
	
	\subsection{A zero in an alternating regime}
	Let $G=E_6$, $t$ of type $A_4A_1T_1$ and $\lambda=\vp_4$, so that $\bar\nu$ lies in the orbit $3A_2$
	of $\rho$. Transporting $\nu$ as in Definition~\ref{def:dlambda} gives $w\nu=(1,1,-2,4,1,1)$ with
	$\varepsilon(w)=1$, and the labels $(a,b)$ of the three $A_2$ components $P_1,P_2,P_3$ of
	Table~\ref{tab:chains} are
	\[
	(a,b)=(3,6),\ (6,3),\ (6,3),\qquad n(a,b)=a^2+ab+b^2=63,\,63,\,63 .
	\]
	The three norms are equal, so Theorem~\ref{thm:zeros}(1) gives $\chi_{\vp_4}(t)=0$. For the adjoint
	representation $\lambda=\vp_2$ one finds instead $(6,3),(3,3),(6,3)$ with norms $63,27,63$, and
	$\chi^\circ_{\vp_2}(t)=3\ne0$.
	
	\section{Tables of values}\label{sec:examples}
	
	Tables~\ref{tab:fundG2}--\ref{tab:fundE8} give the fundamental character
	values. Consider, for example, the two representations of $E_6$ of
	dimensions $2925$ and $27$ with highest weights $\vp_4$ and $\vp_1$.
	For $\vp_4$ the shifted weight belongs to $3A_2$. The character takes
	the value $9$ at $C_3$ and vanishes at $A_4A_1T_1$ by
	Theorem~\ref{thm:zeros}. For $\vp_1$ the shifted weight belongs to an
	orbit of type $A_4A_1T_1$. The character vanishes at both $C_3$ and
	$D_4T_2$, the latter being an entry marked $0^{**}$.

	For the adjoint character the value is $\dim\mathfrak k-\frac12\dim\mathfrak p$.
	For instance, at $E_7T_1$ in $E_8$ we obtain $134-\frac12\cdot114=77$.
	
	\begin{table}[ht]
		\centering
		\small
		\renewcommand{\arraystretch}{1.08}
		\begin{tabular}{@{}crrr@{}}
			\toprule
			$i$ & $\dim V_{\varpi_i}$ & $\tilde A_1T_1$ & $A_2$\\
			\midrule
			1 & 7 & $1$ & $-2$\\
			2 & 14 & $-1$ & $5$\\
			\bottomrule
		\end{tabular}
		\medskip
		\caption{$G_2$: values at the fundamental representations.}
		\label{tab:fundG2}
	\end{table}
	
	\begin{table}[ht]
		\centering
		\small
		\renewcommand{\arraystretch}{1.08}
		\begin{tabular}{@{}crrrr@{}}
			\toprule
			$i$ & $\dim V_{\varpi_i}$ & $A_2\tilde A_2$ & $B_3T_1$ & $C_3T_1$\\
			\midrule
			1 & 52 & $-2$ & $7$ & $7$\\
			2 & 1\,274 & $5$ & $14$ & $14$\\
			3 & 273 & $3$ & $-6$ & $21$\\
			4 & 26 & $-1$ & $-1$ & $8$\\
			\bottomrule
		\end{tabular}
		\medskip
		\caption{$F_4$: values at the fundamental representations.}
		\label{tab:fundF4}
	\end{table}
	
	\begin{table}[ht]
		\centering
		\small
		\renewcommand{\arraystretch}{1.08}
		\begin{tabular}{@{}crrrrrr@{}}
			\toprule
			$i$ & $\dim V_{\varpi_i}$ & $3A_2$ & $A_4A_1T_1$$^\circ$ & $D_4T_2$ & $A_5T_1$ & $D_5T_1$$^\circ$\\
			\midrule
			1 & 27 & $0$ & $-3\omega$ & $0$ & $-9-9\omega$ & $-6-15\omega$\\
			2 & 78 & $-3$ & $3$ & $6$ & $15$ & $30$\\
			3 & 351 & $0$ & $-6-6\omega$ & $0$ & $36\omega$ & $30-69\omega$\\
			4 & 2\,925 & $9$ & $0$ & $9$ & $90$ & $405$\\
			5 & 351 & $0$ & $6\omega$ & $0$ & $-36-36\omega$ & $99+69\omega$\\
			6 & 27 & $0$ & $-3$ & $0$ & $9\omega$ & $9+15\omega$\\
			\bottomrule
		\end{tabular}
		\medskip
		\caption{$E_6$: values at the fundamental representations. Columns marked ${}^\circ$ give $\chi^\circ_\lambda(t)=\lambda(t)^{-1}\chi_\lambda(t)$.}
		\label{tab:fundE6}
	\end{table}
	
	\begin{table}[ht]
		\centering
		\small
		\renewcommand{\arraystretch}{1.08}
		\begin{tabular}{@{}crrrrrr@{}}
			\toprule
			$i$ & $\dim V_{\varpi_i}$ & $A_5A_2$ & $A_6T_1$ & $D_5A_1T_1$ & $D_6T_1$ & $E_6T_1$\\
			\midrule
			1 & 133 & $-2$ & $7$ & $7$ & $34$ & $52$\\
			2 & 912 & $-6$ & $-15$ & $12$ & $120$ & $-222$\\
			3 & 8\,645 & $5$ & $14$ & $14$ & $527$ & $1274$\\
			4 & 365\,750 & $35$ & $35$ & $35$ & $4895$ & $19475$\\
			5 & 27\,664 & $16$ & $-56$ & $16$ & $1132$ & $-2873$\\
			6 & 1\,539 & $0$ & $27$ & $0$ & $189$ & $324$\\
			7 & 56 & $2$ & $-7$ & $2$ & $20$ & $-25$\\
			\bottomrule
		\end{tabular}
		\medskip
		\caption{$E_7$: values at the fundamental representations.}
		\label{tab:fundE7}
	\end{table}
	
	\begin{table}[ht]
		\centering
		\small
		\renewcommand{\arraystretch}{1.08}
		\begin{tabular}{@{}crrrrr@{}}
			\toprule
			$i$ & $\dim V_{\varpi_i}$ & $A_8$ & $E_6A_2$ & $D_7T_1$ & $E_7T_1$\\
			\midrule
			1 & 3\,875 & $5$ & $-13$ & $50$ & $572$\\
			2 & 147\,250 & $-35$ & $-8$ & $181$ & $8227$\\
			3 & 6\,696\,000 & $0$ & $135$ & $756$ & $128061$\\
			4 & 6\,899\,079\,264 & $924$ & $411$ & $5082$ & $14726481$\\
			5 & 146\,325\,270 & $-231$ & $390$ & $1092$ & $1141140$\\
			6 & 2\,450\,240 & $44$ & $71$ & $260$ & $67355$\\
			7 & 30\,380 & $14$ & $5$ & $77$ & $2849$\\
			8 & 248 & $-4$ & $5$ & $14$ & $77$\\
			\bottomrule
		\end{tabular}
		\medskip
		\caption{$E_8$: values at the fundamental representations.}
		\label{tab:fundE8}
	\end{table}
	
	\section{Computations}\label{sec:computations}

	Claude assisted with preliminary numerical experiments and checks of
	the formulas. ChatGPT (OpenAI) assisted in developing and running the
	Python and C++ programs that reconstruct the character ratios from
	the root data, test the congruences and plane sections, and search
	for zeros. It also assisted in deriving the necessary conditions in
	Proposition~\ref{prop:E6necessary}. The accompanying archive contains
	the programs, exact coefficients and logs needed to reproduce
	the calculations.
	
	\subsection{Root data and character evaluations}
We represent the root data by integer matrices and evaluate the
characters over $\Q$ or over finite fields. In fundamental-weight
coordinates put
	$C_{ij}=\langle\alpha_j,\alpha_i^\vee\rangle$. We generate the coroots
	by applying simple reflections to the simple coroots. When there are
	two root lengths, we keep each root with its coroot to test membership
	in $\Phi_t$.

	For Kac labels $s=(s_1,\ldots,s_n)$ put $q=3sC^{-1}$, viewed as a row
	vector. In type $E_7$ we multiply this vector by $4$ to choose the lift
	of order three. Then $\eta(t)=\exp(2\pi i q\eta/9)$. To enumerate
	$W_t\backslash W$, we start with the identity matrix and multiply on
	the right by simple reflections, keeping one matrix $r$ for each
	distinct residue $qr\bmod9$.

	We enumerate $P/3P$ by simple reflections. The exceptional zero cells
	$0^{**}$ are tested on $\Delta_1$ or $\Delta_6$ as in
	Theorem~\ref{thm:regimes}. The following table specifies the base ratios
	$b_{t,\cO}$ in the order of the class columns of Table~\ref{tab:regimes},
	omitting every column outside an alternating regime. We suppress torus
	factors in type labels.
	\begin{center}\small
	\begin{tabular}{lll}
	\toprule
	Group & Orbit & Base ratios in column order\\ \midrule
	$G_2$ & $A_1$ & $1$\\
	$F_4$ & $A_2\widetilde A_2$ & $1,1$\\
	$E_6$ & $3A_2$ & $1,1,1,1$\\
	 & $A_4A_1$ & $-3\omega,\ 3-2\omega$\\
	 & $A_4A_1'$ & $-3\omega,\ -3-5\omega$\\
	 & $D_4$ & $2,12$\\
	 & $A_5$ & $3$\\
	$E_7$ & $A_5A_2$ & $1,1,1,1$\\
	 & $A_6$ & $7,12$\\
	 & $D_5A_1$ & $15,39$\\
	$E_8$ & $A_8$ & $1,1,1$\\
	 & $E_6A_2$ & $2,90$\\
	 & $D_7$ & $117$\\ \bottomrule
	\end{tabular}
	\end{center}
	For instance, at $\lambda=2\vp_8$ in $E_8$ the values at $E_7T_1$ and
	$E_6A_2$ are $2430$ and $27$. Their ratio is $90$, so the base multiplier
	cannot in general be omitted.

	\subsection{Reconstructing all coefficients}
	Write $D(x)=\prod_{\beta\in B_\cO^+}\langle x,\beta^\vee\rangle$ and put
	\[
	 U(x)=\sum_{r\in W_t\backslash W}
	 \varepsilon(r)(r\nu_\cO-\nu_\cO)(t)P_t(rx).
	\]
	The phases in $U$ are held fixed even when $x$ lies outside the coset.
	Theorem~\ref{thm:reduction} and the nonzero base values give the identity
	\[
	 g_{t,\cO}(x)=b_{t,\cO}\,
	 \frac{U(x)D(\nu_\cO)}{U(\nu_\cO)D(x)}
	 \qquad(D(x)\ne0).
	\]
We can therefore interpolate anywhere in the open positive chamber.

	Suppose there are $m$ monomials of weighted degree $d$ in the chosen
	invariants. We evaluate them and the preceding expression first at
	$\nu_\cO$ and then at $m+3$ weights whose labels lie between $1$ and
	$47$. The file \texttt{fit.py} specifies the order and the random seed.
In each case the first $m$ rows form a nonsingular matrix.
Writing each coefficient in the basis $1,\omega$ of $\Q(\omega)$
over $\Q$ gives two rational systems. Their solutions determine the
polynomial uniquely since the monomials span the invariants of degree
$d$. In every case the polynomial also satisfies the four unused equations.

	Each coefficient file records the linear forms defining the invariants
	and a pair of rational numbers for each coefficient. The accompanying
	index identifies the rank, class and orbit in each filename.

	\subsection{Valuations and geometric tests}
For the simplex tests we substitute $x=\nu_\cO+3\mu$ in each linear
form. Within each power sum or product we divide the forms by the same
common power of three and absorb the resulting factor into the coefficient.
We then multiply the congruence by a power of three to clear the remaining
factors of three from the denominators. The other denominators are units
and can be inverted modulo the chosen power of three. The program reduces
each product before the next multiplication. In degree
	$24$ the modulus is $3^{20}<2^{32}$, so products of two residues fit into
	unsigned $64$-bit integers. For the $A_8$ cases the script instead makes the
	formal substitution from Theorem~\ref{thm:units}.

	The vectors below are used with $\omega\mapsto536887297$ modulo
	$1073741827$. The file \texttt{planes.py} computes both resultant gcds
	and the derivatives at the remaining point. For the partial factorizations
	\texttt{more.py} also tests divisibility before reduction in characteristic zero.

	\subsection{Finite searches}
In the first $E_7$ search we chose one Weyl group matrix for each
residue and reduced the degree-nine polynomial modulo $1000003$.
We checked the five remaining candidates by evaluating the Weyl sum
exactly. In the second search we used the congruence of
Proposition~\ref{prop:zerosE7}. In this box the bounds
	$|q_j|\le5\cdot105^j$, $|e|\le105^5$, $s\le105^2$ and $|z|\le106$
	keep the sum of the absolute values of the terms below $10^{33}$.
	For Proposition~\ref{prop:E6off} we use the unscaled labels with
	bounds $9$ and $30$ and the lattice congruence given in its proof.

	\subsection{The search on the \texorpdfstring{$3A_2$}{3A2} orbit in type \texorpdfstring{$E_6$}{E6}}\label{sec:E6search}
Proposition~\ref{prop:E6necessary} reduces the search to a comparison
of norm classes. Put $M=3^7$. For each pair $(r,s)$ with $1\le r,s\le600$,
we record $N(r,s)\bmod M$ and $C(r,s)\bmod3$. We discard pairs for
which $3\mid C(r,s)$ and call a remaining pair positive if
$C\equiv1\pmod3$ and negative if
	$C\equiv-1\pmod3$. A zero requires two positive pairs in the same
	norm class $x\bmod M$ and a negative pair in a class $z\bmod M$
	with $v_3(x-z)=2$.

	To test $K$ modulo $M$ we need only one representative of each
	sign and norm class. By~\eqref{eq:E6disc}, $C^2\equiv4N^3\pmod{3^5}$.
	For two pairs of the same sign, the sum of their cubic invariants is
	a unit at $3$. Thus the norm class and the sign determine $C$ modulo
	$3^5$. Now interchange the first and third pairs in~\eqref{eq:E6split}.
	The two terms in the resulting expression for $K$ have factors $z-y$
	and $9$, respectively. Both are divisible by $9$, so changing the
	cubic invariants by multiples of $3^5$ leaves $K$ unchanged modulo
	$3^7$. The norms themselves are already fixed modulo $3^7$.

	Using the same positive representative twice in this test leaves
	$729$ choices for the two norm classes. Within each choice we list
	the two positive pairs in lexicographic order, allowing equality.
	We retain the tuples satisfying $v_3(x-y)=2+v_3(u-v)$, test both
	equations modulo $1009$, and evaluate $H$ and $K$ over $\Z$ at the
	remaining tuples.
	\begin{center}
	\begin{tabular}{@{}lr@{}}
	\toprule
	Stage & Number of tuples\\ \midrule
	Ordered tuples on the base coset & $15\,552\,000\,000\,000\,000$\\
	Ordered tuples in the surviving classes & $9\,759\,046\,887$\\
	Representatives up to permutation & $1\,636\,384\,374$\\
	After the valuation test & $628\,219\,945$\\
	Common zeros modulo $1009$ among these & $41\,900$\\
	Common zeros over $\Z$ & $0$\\
	\bottomrule
	\end{tabular}
	\end{center}
	The coset congruence accounts for the first count, $600^6/3$.
	To recover the second count from the third, we count each representative
	three times if its positive pairs coincide and six times otherwise.
We repeated the search with the same norm classes, omitting the
valuation test and replacing $1009$ by $503$. Of the $281\,049$
tuples satisfying both congruences, none gave a common zero over $\Z$.

	The sum of the absolute coefficients of $H$ is $4682$. Each monomial
	contains either four norms and one cubic or one norm and three cubics.
	For labels bounded by $B=600$ we have $N\le3B^2$ and $|C|\le9B^3$.
	Thus the absolute sum is at most $4682\cdot2187 B^{11}<2^{127}$.
	We use signed $128$-bit integers for the exact evaluations and the
	test modulo $M$. For the two smaller moduli, reduction of the inputs
	gives the bound $4682\cdot1008^5<2^{63}$.
	The directory \texttt{E6} in the accompanying archive contains both
	searches and a symbolic check against Table~\ref{tab:E6P}.
	\begin{table}[ht]
		\centering
		\scriptsize
		\renewcommand{\arraystretch}{1.05}
		\setlength{\tabcolsep}{3pt}
		\begin{tabular}{@{}llllll@{}}
			\toprule
			$G$ & $t$ & $\cO$ & $u_1$ & $u_2$ & $u_3$\\
			\midrule
			$E_6$ & $A_5T_1$ & $A_4A_1T_1$ ($\lambda_\cO=\vp_1$) & $(-4,0,3,3,5,-4)$ & $(-2,4,4,3,1,4)$ & $(3,2,4,2,-2,-5)$\\
			$E_6$ & $A_5T_1$ & $A_4A_1T_1'$ ($\lambda_\cO=\vp_6$) & $(-4,2,-5,5,2,5)$ & $(0,-2,1,-1,0,0)$ & $(1,3,5,-4,0,-4)$\\
			$E_6$ & $A_5T_1$ & $3A_2$ & $(-3,5,4,-1,-5,0)$ & $(0,2,1,-4,1,4)$ & $(3,2,-4,1,3,4)$\\
			$E_6$ & $D_5T_1$ & $A_5T_1$ & $(1,4,2,3,3,-5)$ & $(4,-2,-3,-5,3,5)$ & $(-4,4,1,2,-3,2)$\\
			$E_6$ & $D_5T_1$ & $D_4T_2$ & $(3,-1,3,1,5,-1)$ & $(3,5,3,2,1,1)$ & $(-2,-1,-1,-5,-5,-3)$\\
			$E_6$ & $D_5T_1$ & $A_4A_1T_1$ ($\lambda_\cO=\vp_1$) & $(-2,-1,2,2,3,2)$ & $(1,3,5,-5,-1,0)$ & $(2,-4,2,3,-1,2)$\\
			$E_6$ & $D_5T_1$ & $A_4A_1T_1'$ ($\lambda_\cO=\vp_6$) & $(2,0,-4,-2,1,-3)$ & $(2,-5,-4,-5,2,4)$ & $(3,-4,4,-2,-2,-4)$\\
			$E_6$ & $D_5T_1$ & $3A_2$ & $(-5,0,5,4,4,2)$ & $(-3,3,-2,2,4,-3)$ & $(4,3,-1,-4,1,5)$\\
			$E_7$ & $D_6T_1$ & $A_6T_1$ & $(-3,3,-2,1,-5,-4,1)$ & $(-4,-5,0,5,0,-5,-5)$ & $(3,2,0,5,-1,2,0)$\\
			$E_7$ & $D_6T_1$ & $D_5A_1T_1$ & $(4,3,-2,1,4,0,2)$ & $(4,-2,5,-4,3,1,-5)$ & $(-2,5,-3,-5,5,3,-5)$\\
			$E_7$ & $D_6T_1$ & $A_5A_2$ & $(-3,5,3,-2,3,-3,-3)$ & $(5,-3,1,-1,1,3,1)$ & $(-4,1,-1,-3,0,-3,-1)$\\
			$E_7$ & $E_6T_1$ & $A_6T_1$ & $(3,3,-1,-4,-2,-2,-5)$ & $(-4,2,5,0,1,3,5)$ & $(-3,-5,0,-3,0,3,5)$\\
			$E_7$ & $E_6T_1$ & $D_5A_1T_1$ & $(-3,-4,5,-5,0,-3,5)$ & $(5,-4,3,0,-1,4,-4)$ & $(-1,0,-3,-1,-1,-4,-5)$\\
			$E_7$ & $E_6T_1$ & $A_5A_2$ & $(5,-2,-3,-1,-1,3,-1)$ & $(0,-3,1,-2,5,-5,4)$ & $(5,2,1,0,3,-3,3)$\\
			$E_8$ & $D_7T_1$ & $A_8$ & $(0,-1,-2,3,-3,4,4,-2)$ & $(-3,-4,0,2,-4,-4,1,-1)$ & $(4,-1,5,-4,0,2,2,-4)$\\
			$E_8$ & $E_7T_1$ & $D_7T_1$ & $(-3,1,-1,0,-4,0,-1,2)$ & $(-1,-3,3,5,-1,-2,0,-3)$ & $(3,-4,-1,-1,4,2,5,1)$\\
			$E_8$ & $E_7T_1$ & $E_6A_2$ & $(-5,-4,-3,0,-2,2,-2,4)$ & $(5,-3,-1,-4,4,1,3,5)$ & $(4,3,-3,-4,-5,-1,1,-5)$\\
			$E_8$ & $E_7T_1$ & $A_8$ & $(-3,-5,2,0,-1,2,-2,0)$ & $(-1,3,1,-1,-2,4,-5,1)$ & $(-4,5,5,3,5,3,-1,2)$\\
			\bottomrule
		\end{tabular}
		\medskip
		\caption{Plane bases $u_1,u_2,u_3$ in fundamental-weight coordinates
		for Theorem~\ref{thm:nonfactor}. The two $E_6$ orbits of type $A_4A_1T_1$
		are distinguished by $\lambda_\cO$.}
		\label{tab:nonfactoru}
	\end{table}

	\section{Further questions}\label{sec:remarks}

Of the $28$ alternating regimes, only one remains undecided.
In type $E_6$, Corollary~\ref{cor:E6box} excludes zeros when all six
scaled labels lie between $1$ and $600$. Yet the polynomial $F$ has
a zero in the $3$-adic closure of the base coset
(Proposition~\ref{prop:E6open}). Thus no congruence modulo a fixed
power of $3$ can settle the question.

\medskip
\noindent\textbf{Question 1.}
Let $t$ represent the class $D_5T_1$ in $E_6$. Does
$\chi_\lambda(t)\ne0$ hold for every dominant weight $\lambda$ for
which $\lambda+\rho$ lies modulo $3P$ in the orbit $3A_2$?
More generally, must every integral zero of $F$ in $P$ lie on a
root hyperplane (Remark~\ref{rem:E6heur})?

\medskip
In type $E_7$, Proposition~\ref{prop:zerosE7} gives five primitive
zeros. Each gives infinitely many zeros by replacing $\lambda+\rho$
by $c(\lambda+\rho)$ for positive integers $c$ prime to $3$.

\medskip
\noindent\textbf{Question 2.}
For the class $D_6T_1$ in $E_7$ on the orbit $D_5A_1T_1$, are there
infinitely many primitive zeros? If there are only finitely many,
do the five in Proposition~\ref{prop:zerosE7} exhaust them?

\medskip
\noindent\textbf{Question 3.}
Can one recover the order on residue orbits in Remark~\ref{rem:order}
directly from the root data, without computing character values?
Why do the dual centralizers of principal involutions occur in the
partial factorizations of Theorem~\ref{thm:partial}?

\medskip
In ongoing work~\cite{KarO46}, we study elements of adjoint orders
$4$ and $6$ by the same method.

\medskip
\noindent\textbf{Question 4.}
For which classes of adjoint order $5$ in the exceptional groups does
the residue of $\lambda+\rho$ modulo $5P$ determine whether
$\chi_\lambda(t)$ vanishes?

	\section*{Acknowledgements}
	The author thanks Prof. Dipendra Prasad for his guidance and encouragement.
	
	\section*{Statements and Declarations}
	
	\subsection*{Funding}
	No funding was received to assist with the preparation of this manuscript.
	
	\subsection*{Competing interests}
	The author has no relevant financial or non-financial interests to disclose.
	
	\subsection*{Ethics approval}
	Not applicable. This is a purely mathematical study; it does not involve human
	participants, human data or animals.
	
	\subsection*{Data availability}
	The supplementary archive \texttt{Order3\_checks.zip} contains all $28$ coefficient files, the
	reconstruction and verification programs, and the computation logs.
	The files specify the invariant coordinates as well as the coefficients.
	
	\section*{Declaration of generative AI use in manuscript preparation}
	The author used ChatGPT to conduct numerical experiments, check formulas,
	search the literature and improve the presentation of the manuscript.
	Some of the patterns studied in this paper were first observed through
	these experiments. All theorems were proved by the author. The author
	has reviewed the entire manuscript and takes full responsibility for
	its content.


\begin{thebibliography}{99}
		
		\bibitem{AK} Ayyer, A., Kumari, N.: Factorization of classical characters twisted by
		roots of unity. J. Algebra 609, 437--483 (2022).
		\url{https://doi.org/10.1016/j.jalgebra.2022.06.015}
		
		\bibitem{Bou} Bourbaki, N.: Lie Groups and Lie Algebras, Chapters 4--6. Springer,
		Berlin (2002). \url{https://doi.org/10.1007/978-3-540-89394-3}
		
		\bibitem{Hum} Humphreys, J.E.: Reflection Groups and Coxeter Groups. Cambridge Stud. Adv.
		Math. 29, Cambridge University Press, Cambridge (1990)
		
		\bibitem{Kac} Kac, V.G.: Infinite-Dimensional Lie Algebras, 3rd edn. Cambridge
		University Press, Cambridge (1990)
		
		\bibitem{Kar} Karmakar, C.: Character values at elements of order 2. Proc. Indian Acad.
		Sci. Math. Sci. 135, Article 41 (2025).
		\url{https://doi.org/10.1007/s12044-025-00847-0}
		
		\bibitem{KarF4} Karmakar, C.: Characters of $F_4(\C)$ at involutions. Preprint,
		arXiv:2610.05116 (2026). \url{https://doi.org/10.48550/arXiv.2610.05116}
		
		\bibitem{KarE} Karmakar, C.: Characters of $E_6(\C)$, $E_7(\C)$ and $E_8(\C)$ at
		involutions. Preprint, arXiv:2612.01171 (2026).
		\url{https://doi.org/10.48550/arXiv.2612.01171}
		
		\bibitem{KarO46} Karmakar, C.: Characters of complex exceptional Lie groups at
		elements of order $4$ and $6$ (work in progress).
		
		\bibitem{Kos} Kostant, B.: On Macdonald's $\eta$-function formula, the Laplacian and
		generalized exponents. Adv. Math. 20, 179--212 (1976). \url{https://doi.org/10.1016/0001-8708(76)90186-9}
		
		\bibitem{LR} Littlewood, D.E., Richardson, A.R.: Immanants of some special matrices. Q.
		J. Math. os-5, 269--282 (1934). \url{https://doi.org/10.1093/qmath/os-5.1.269}
		
		\bibitem{NPP} Nadimpalli, S., Pattanayak, S., Prasad, D.: Character theory at a torsion
		element. Preprint, arXiv:2504.14684 (2025). \url{https://doi.org/10.48550/arXiv.2504.14684}
		
		\bibitem{Polo} Polo, P.: Roots of height divisible by $m$ and dimension of a related
		representation. Proc. Indian Acad. Sci. Math. Sci. 136, Article 26 (2026).
		\url{https://doi.org/10.1007/s12044-026-00874-5}
		
		\bibitem{Pr} Prasad, D.: A character relationship on $\GL_n(\C)$. Israel J. Math. 211,
		257--270 (2016). \url{https://doi.org/10.1007/s11856-015-1273-6}
		
		\bibitem{Re1} Reeder, M.: Torsion automorphisms of simple Lie algebras. Enseign. Math.
		(2) 56(1--2), 3--47 (2010). \url{https://doi.org/10.4171/lem/56-1-1}
		
		\bibitem{Re2} Reeder, M.: Weyl group characters afforded by zero weight spaces.
		Transform. Groups 29(3), 1161--1198 (2024).
		\url{https://doi.org/10.1007/s00031-022-09709-9}
		
		\bibitem{St} Steinberg, R.: Torsion in reductive groups. Adv. Math. 15, 63--92 (1975). \url{https://doi.org/10.1016/0001-8708(75)90125-5}
		
	\end{thebibliography}
\end{document}